\documentclass[11pt,a4paper]{article}
\usepackage[margin=1in]{geometry}
\usepackage[T1]{fontenc}
\usepackage[utf8]{inputenc}
\usepackage{lmodern}
\usepackage{amsmath,amssymb,amsthm,mathtools}
\usepackage{microtype}
\usepackage{graphicx}
\usepackage{tikz}
\usetikzlibrary{arrows.meta}
\usepackage{aliascnt}
\usepackage{xcolor}
\usepackage{bm}

\usepackage[numbers,sort&compress]{natbib}

\usepackage{enumitem}
\usepackage[hidelinks]{hyperref}
\usepackage[nameinlink,noabbrev]{cleveref}
\providecommand{\doi}[1]{\href{https://doi.org/#1}{doi: \nolinkurl{#1}}}
\hypersetup{pdftitle={A Toolbox for Quantitative Rate Comparisons of the Long- and Short-Time Decay of Degenerately Dissipative Systems},
  pdfauthor={Marco Roschkowski and Hannes Gernandt},
  pdfsubject={A Toolbox for Quantitative Rate Comparisons of the Long- and Short-Time Decay of Degenerately Dissipative Systems}}
\numberwithin{equation}{section}
\newtheorem{theorem}{Theorem}[section]
\newaliascnt{proposition}{theorem}
\newtheorem{proposition}[proposition]{Proposition}
\aliascntresetthe{proposition}
\newaliascnt{corollary}{theorem}
\newtheorem{corollary}[corollary]{Corollary}
\aliascntresetthe{corollary}
\newaliascnt{assumptions}{theorem}
\newtheorem{assumptions}[assumptions]{Assumptions}
\aliascntresetthe{assumptions}
\newaliascnt{lemma}{theorem}
\newtheorem{lemma}[lemma]{Lemma}
\aliascntresetthe{lemma}
\theoremstyle{definition}
\newaliascnt{definition}{theorem}
\newtheorem{definition}[definition]{Definition}
\aliascntresetthe{definition}
\newaliascnt{example}{theorem}
\newtheorem{example}[example]{Example}
\aliascntresetthe{example}
\theoremstyle{remark}
\newaliascnt{remark}{theorem}
\newtheorem{remark}[remark]{Remark}
\aliascntresetthe{remark}
\crefname{theorem}{Theorem}{Theorems}
\crefname{proposition}{Proposition}{Propositions}
\crefname{corollary}{Corollary}{Corollaries}
\crefname{lemma}{Lemma}{Lemmas}
\crefname{definition}{Definition}{Definitions}
\crefname{example}{Example}{Examples}
\crefname{remark}{Remark}{Remarks}
\crefname{section}{Section}{Sections}
\crefname{appendix}{Appendix}{Appendices}
\setlist[enumerate]{label=\textup{(\roman*)},leftmargin=*,itemsep=3pt}
\newcommand{\HH}{\mathcal H}

\newcommand{\BB}{\mathcal B}
\newcommand{\DD}{\mathcal D}

\newcommand{\TT}{\mathbb T}
\newcommand{\NN}{\mathbb N}
\newcommand{\MM}{\mathcal M}
\newcommand{\RR}{\mathbb R}
\newcommand{\CC}{\mathbb C}
\newcommand{\dd}{\,\mathrm d}
\newcommand{\ii}{\mathrm i}

\newcommand{\Id}{\mathcal I}

\newcommand{\opB}{\mathcal B}
\newcommand{\opC}{\mathcal C}
\newcommand{\opG}{\mathcal G}
\newcommand{\opJ}{\mathcal J}
\newcommand{\opK}{\mathcal K}
\newcommand{\opR}{\mathcal R}
\newcommand{\opS}{\mathcal S}
\newcommand{\opT}{\mathcal T}
\newcommand{\opU}{\mathcal U}

\newcommand{\PiInf}{\mathsf\Pi_{\!\infty}}

\DeclareMathOperator{\Ran}{Ran}
\DeclareMathOperator{\Rea}{Re}
\DeclarePairedDelimiter{\norm}{\lVert}{\rVert}

\DeclarePairedDelimiterX{\ip}[2]{\langle}{\rangle}{#1,#2}

\newcommand{\bigO}{\mathcal{O}}
\newcommand{\smallO}{o}
\allowdisplaybreaks[2]
\title{A Toolbox for Quantitative Rate Comparisons of the Long-~and~Short-Time Decay of Degenerately Dissipative Systems}
\author{%
  Marco Roschkowski\thanks{Corresponding author.}\qquad Hannes Gernandt\\[0.45em]
  {\small Department of Mathematics and Computer Science, University of Wuppertal,}\\
  {\small Gaußstraße 20, 42119 Wuppertal, Germany}\\[0.15em]
  {\small\href{mailto:roschkowski@uni-wuppertal.de}{\nolinkurl{roschkowski@uni-wuppertal.de}}\qquad
  \href{mailto:gernandt@uni-wuppertal.de}{\nolinkurl{gernandt@uni-wuppertal.de}}}%
}
\date{}

\begin{document}
\maketitle

\begin{abstract}
In this paper, we contribute a modular toolbox which allows one to compare rates of the long- and short-time asymptotics of degenerately dissipative systems quantitatively, both for uniform and non-uniform long-time decay rates.
It is based on a transfer property which allows one to reduce the computation of the long- and short-time asymptotics of a system to that of a simpler one. 
This so-called comparison principle states that two degenerately dissipative systems with the same conservative part and comparable dissipative parts have the same decay order in the short-time limit and, up to a factor that can explicitly be computed, the same long-time decay rate. We show that this implies several consequences through bootstrapping arguments.
In particular, we consider systems admitting a modal decomposition which were already studied in this context. We can generalize recent results with bounded mode operators to a class with unbounded mode operators. Moreover, we also obtain the Taylor expansions up to the leading decay order in the short-time limit. It is shown that the long-time decay rate associated to the base mode already implies a bound of the same order for all higher modes.  
We also show that the algebraic decay rates for kinetic equations without confinement are automatic for degenerately dissipative systems with exponential decay uniformly for modes on the unit sphere and do not depend on a diffusive scaling hypothesis. The results are applied to linear and a class of nonlinear BGK-type models where we obtain new results on the short-time behavior.
\end{abstract}

\begin{quote}
\small\noindent\textit{Keywords.}\enspace Short-time, Hypocoercivity, Stability, Hypocoercivity without Confinement, Gramian, Nonlinear, BGK Equation, Modal Decomposition, Comparison Principle
\end{quote}

\section{Introduction}\label{sec:introduction}

\subsection{Motivation}

Degenerately dissipative systems, in which the dynamics split into a conservative and a dissipative part, are common in mathematical physics and include kinetic transport equations \cite{boltzmann1970weitere, bhatnagar1954model}, abstract differential equations in Hilbert spaces \cite{achleitner2025hypocoercivity, AmmariTucsnak2001},
damped hyperbolic systems \cite{beauchard2011large, BardosLebeauRauch1992, AnantharamanLeautaud2014}, thermoelasticity \cite{LebeauZuazua1999}, fluid dynamics \cite{AchleitnerArnoldMehrmann2025}, open quantum systems \cite{fang2025mixing, temme2013lower} and port-Hamiltonian systems \cite{VanDerSchaftJeltsema2014, VanDerSchaftMaschke2002, roschkowski2025long}. What these systems have in common is that the standard energy method arising from computing the time-derivative of the energy and integrating is typically not sufficient to derive a decay towards the set of global equilibria \cite{villani2009hypocoercivity}.
The applications in this paper concern kinetic equations, but our results can certainly also be applied in the other application domains listed above, since kinetic equations cover a substantial fraction of the difficulties that can arise for other degenerately dissipative systems \cite{villani2009hypocoercivity}.

A linear (time-invariant) degenerately dissipative system is of the form
\begin{equation}\label{eq:system intro}
    \dot{x}(t) = (\opJ - \opR) x(t)
\end{equation}
where the conservative part $\opJ: \DD(\opJ) \subset \HH \to \HH$ is a  closed skew-symmetric operator and the dissipative part $\opR: \DD(\opR) \subset \HH \to \HH$  is a  closed symmetric accretive operator on a Hilbert space $\HH$. We will assume that $\opJ - \opR$ generates a contraction semigroup $(\opT(t))_{t\ge 0}$.
Uniform long-time estimates of the form
\begin{equation}\label{eq:long-time intro}
    \exists C, \kappa >0 :\, \forall t\ge 0:\, \norm{\opT(t)} \le C \mathrm{e}^{-\kappa t}
\end{equation}
are studied quantitatively in hypocoercivity \cite{villani2009hypocoercivity, dolbeault2015hypocoercivity, carrapatoso2024special, evans2019quantitative}. 
Algebraic long-time decay rates of the form
\begin{equation}\label{eq:long-time intro poly}
    \begin{split}
        &\exists K, \gamma > 0:\, \forall t\ge 0, x_0\in \DD(\opJ-\opR):\\&\quad \norm{\opT(t)x_0} \le K (1 + t)^{-\gamma} \bigl(\|x_0\| + \|(\opJ - \opR)x_0\|\bigr)
    \end{split}
\end{equation}
were, for example, considered in \cite{borichev2010optimal, paunonen2019asymptotics, chill2023nonuniform}.
In the context of hypocoercivity, polynomial decay rates were studied in
\cite{bouin2020hypocoercivity, bouin2021hypocoercivity, bouin2022fractional}.
Uniform short-time estimates 
\begin{equation}\label{eq:short-time intro}
    \exists c >0:\, \norm{\opT(t)}^2 = 1 - c t^a + \smallO(t^a), \quad t\to 0_+
\end{equation} 
and the weaker estimate using the Theta-notation 
\begin{equation}\label{eq:short-time intro theta}
\norm{\opT(t)}^2 = 1 - \Theta(t^a), \quad t\to 0_+
\end{equation} 
which means 
\[
\exists \tau, c_1, c_2 > 0:\, 1 - c_1t^{a} \le \|\opT(t)\|^2 \le 1 - c_2t^{a}, \quad 0 \le t \le \tau
\]
were recently studied in \cite{achleitner2023short, achleitner2025hypocoercivity, arnold2026cayley, achleitner2023concepts} using Kalman-type rank conditions, in \cite{Monmarche2018GammaPreprint} using a generalized $\Gamma$-calculus and already in \cite{herau2007short} using short-time regularization effects of certain PDEs with recent work building on this in \cite{zhang2020hypocoercivity, bouin2026quantitative}. This is also closely connected to the  minimal energy needed to control an open-loop system \cite{trelat2026two, trelat2026optimal, seidman1988violent}.
If $\opJ$ and $\opR$ are bounded, then Theorem~4.1 in \cite{achleitner2025hypocoercivity} states that
\eqref{eq:short-time intro} holds with $a = 2m+1$
where $m \in \NN_0$ is the smallest integer (if existent) such that
$\sum\limits_{j=0}^m (\opJ^*)^j \opR\opJ^j$ is coercive, the so-called \emph{hypocoercivity index} of $\opC = \opR - \opJ$. Here we take a different approach.

\subsection{Main contribution}
The goal of this paper is to contribute a modular toolbox to quantitatively compare estimates of the form \eqref{eq:long-time intro} -- \eqref{eq:short-time intro theta} through our comparison principle and several bootstrapping techniques.

\noindent
\textbf{Comparison principle:}
Let $\opR_1,\opR_2$ be closed accretive symmetric operators on $\mathcal{H}$ with $\DD(\opR_1) = \DD(\opR_2)$ and consider given solutions of
\begin{equation}\label{eq:twoclosedloop}
    \dot x_j(t)=(\opJ-\opR_j)x_j(t),
    \qquad x_j(0)=x_0,\qquad j=1,2.
\end{equation}
The comparison principle can be formulated as follows. If
\begin{equation}\label{eq:A-bound abstract}
    \begin{split}
        \forall x \in \DD(\opR_1) = \DD(\opR_2): \,  A^{-1}\ip{x}{{\opR_1}x}&\le \ip{x}{{\opR_2}x}\le A\ip{x}{{\opR_1}x}
    \end{split}
\end{equation}
holds for some $A \ge 1$, then under sufficient regularity of the solutions of \eqref{eq:twoclosedloop},
it holds that
\begin{equation*}
 \begin{aligned}
 A^{-1}\int_0^t \ip{x_1(s)}{{\opR_1}x_1(s)} \, \mathrm{d}s
 &\le\int_0^t \ip{x_2(s)}{{\opR_2}x_2(s)} \, \mathrm{d}s \le A\int_0^t \ip{x_1(s)}{{\opR_1}x_1(s)} \, \mathrm{d}s.
 \end{aligned}
\end{equation*}
Since $\frac{\mathrm{d}}{\mathrm{d}t}\|x_j(t)\|^2 = -2 \ip{x_j(t)}{{\opR_j} x_j(t)}$, the comparison principle shows that the energy losses in the two
systems \eqref{eq:twoclosedloop} have the same leading order of decay in the short-time limit. Combining the comparison principle with suitable bootstrapping arguments yields that \eqref{eq:long-time intro}, \eqref{eq:long-time intro poly} and \eqref{eq:short-time intro theta} hold for $\opR = \opR_1$ if and only if they hold for $\opR = \opR_2$ with quantitative  estimates of the corresponding rates. Moreover, it also holds for a class of time-dependent $\opR_j(t)$ which allows the application to some nonlinear equations.
Related results were already obtained in the case where the dissipative part is bounded \cite{chill2023nonuniform, paunonen2019asymptotics} with time-dependent constants in the final estimate for the energy losses.

\noindent
\textbf{Modal decompositions:} We generalize the results about
modal decompositions in
\cite{roschkowski2025long,achleitner2025modal,achleitner2025hypocoercivity}
by relaxing their assumptions and strengthening their conclusions. 
These arise, for example, using Fourier series to transform the system into a family of simpler systems and can also be used to study short-time asymptotics \cite{achleitner2025modal, roschkowski2025long}.
Here $I$ is a nonempty countable index set,
$(\omega_i)_{i\in I}$ satisfies $|\omega_i|\ge1$ for every $i \in I$ and
$|\omega_{i_0}|=1$ for some $i_0\in I$. On
$\HH_I=\bigoplus_{i\in I}\HH$, we consider
$\opC_I=\bigoplus_{i\in I}(\opR - \omega_i\opJ_1)$ where $\opJ_1$ is a closed skew-symmetric operator on $\HH$ and $\opR$ is closed symmetric and accretive and $-\opC_I$ generates a semigroup on $\HH_I$. Given $|\omega|\ge 1$, we call $ \omega \opJ_1 - \opR$ a \emph{mode operator}.
Modal decompositions were first used for the investigation of the long-time behavior \cite{achleitner2016bgk, achleitner2018bgk, arnold2021sharpening, arnold2021large, achleitner2017optimal}. With $(\opT_\omega(t))_{t\ge 0}$ being the semigroup generated by $\omega\opJ_1 - \opR$, we obtain the new transfer principle
\begin{align*}
    &\exists C > 1, \kappa > 0:\,\forall t\ge 0: \norm{\opT_1(t)} \le C \mathrm{e}^{-\kappa t} \\& \quad\implies \forall t\ge 0:\, \norm{\opT_\omega(t)} \le \mathrm{e}^{\frac{C^2 - 1}{2|\omega| C^2}}\mathrm{e}^{-\frac{\kappa}{2} \frac{C^2 - 1}{2 C^2 \log C}t}
\end{align*}
for all $\omega \in \RR \setminus (-1, 1)$. This result is interesting for two reasons. Firstly, it shows that a long-time bound of the base mode with rate $\kappa$ essentially forces all higher modes to decay with rate at least $\frac{\kappa}{2}$ up to the factor $\frac{C^2 - 1}{2 C^2 \log C}$ which converges to $1$ as $C\to 1_+$ and decays logarithmically as $C \to \infty$. Secondly, $\mathrm{e}^{\frac{C^2 - 1}{2|\omega| C^2}} \to 1$ as $|\omega| \to \infty$ which means, in slightly informal language that $\omega \opJ_1 - \opR$ effectively shows coercive behavior for large frequencies $\omega$.
The latter has already been observed in the hypocoercivity literature \cite{ArnoldSignorello2022, achleitner2025modal} and is related to the adiabatic theorem
\cite{avron2012adiabatic, burgarth2019adiabatic} and ergodic averaging properties \cite{eisner2015ergodic}. We also obtain a related statement about diffusive scaling \cite{dolbeault2015hypocoercivity}.

Existing methods to estimate the short-time decay fall in two categories. Early works \cite{gadat2013spectral, arnold2022propagator, miclo2013etude} exactly compute $\|\opT_I(t)\|$ for all $t \ge 0$ by reducing it to the computation of the norm of a single matrix exponential.
The second category of estimates assumes that $\opJ_1$ and $\opR$ are bounded and produces 
\begin{equation}
    \|\opT_I(t)\|^2 = 1 - \Theta(t^{2m+1}) \label{eq:theta}
\end{equation}
as $t \to 0_+$  where $m$ is the hypocoercivity index of $\opC = \opR - \opJ_1$,
see \cite{roschkowski2025long, achleitner2025modal, achleitner2025hypocoercivity}. Our approach strengthens these results in two ways. We do not assume boundedness of $\opJ_1$ or $\opR$ but instead show that each of the bounds for the semigroup $(\opT_1(t))_{t \ge 0}$ generated by $\opJ_1 - \opR$,
\[
\begin{gathered}
\|\opT_1(t)\|^2 = 1 - \Theta(t^a),\quad \|\opT_1(t)\|^2 = 1 - c t^a + \smallO(t^a), \\
\|\opT_1(t)\|^2 = 1 - c t^a + \bigO(t^{a+1})
\end{gathered}
\]
as $t \to 0_+$
also holds with $\|\opT_I(t)\|^2$ in place of $\|\opT_1(t)\|^2$ under assumptions that are common for kinetic equations \cite{dolbeault2015hypocoercivity}. In particular, we do not use a hypocoercivity index and we get stronger bounds than \eqref{eq:theta}. 

\noindent
\textbf{Hypocoercivity without confinement:} The comparison principle can be used to obtain a general result on hypocoercivity without confinement \cite{bouin2020hypocoercivity}. A special case of our result concerns kinetic equations without external potential where $\opJ = - v \cdot \nabla_\zeta$ and where $\opR$ is invariant under translation in the $\zeta$-variable and rotationally symmetric in the $v$-variable and acts only in the latter. With $\MM = (2\pi)^{-d/2} \mathrm{e}^{-|v|^2/2}$, we show that if a uniform long-time bound holds when the system is considered on $L^2(\TT^d \times \RR^d; \MM^{-1} \dd\zeta \dd v)$, then we obtain a long-time polynomial bound with the same rate as for the heat equation
if it is considered on
$L^2(\RR^d \times \RR^d; \MM^{-1} \dd\zeta \dd v)$. In particular, we do not use the assumption $\Pi \opJ \Pi = 0$ with $\Pi$ being the projection onto $\ker \opR$ that \cite{bouin2020hypocoercivity} used which means that our results can be applied to equations with more than one local conservation law \cite{dolbeault2015hypocoercivity}. In fact, we prove a technical theorem that, in slightly informal language states that the transfer to polynomial from exponential rates is a generic property of degenerately dissipative systems when switching from the flat torus to the full space for the spatial variable. However, our result is weaker than Theorem~1 in \cite{bouin2020hypocoercivity} in one regard, namely that \cite{bouin2020hypocoercivity} allows a certain class of choices for $\opR$ that are not symmetric.

\noindent
\textbf{Nonlinear BGK-type models:}
We illustrate how to apply our framework to a class of nonlinear BGK-type models of the form
\begin{equation}\label{eq:abstract system nonlinear}
    \partial_t f = \opJ f -\sigma(f)  \opR_2 f
\end{equation}
where $f$ is the distribution function, $\opJ = - v \cdot \nabla_\zeta$ the free transport operator and $\opR_2$ is contained in a family of possibly unbounded linear collision operators. Assuming periodic boundary conditions in the $\zeta$-variable, the transport operator admits a modal decomposition $\opJ = \bigoplus\limits_{k \in \mathbb{Z}^d} (-\ii v \cdot k)$. However, this cannot be directly exploited because of the nonlinearity arising from the state-dependent factor $\sigma(f)$. For the model considered here, a priori bounds yield that $A^{-|\alpha|} \le \sigma(f) \le A^{|\alpha|}$ for some $\alpha \in \RR$ and $A > 1$. Given a fixed solution $f$ of \eqref{eq:abstract system nonlinear}, we set $\opR_f(t) = \sigma(f(t)) \opR_2$, hence \[
\forall h \in \DD(\opR_2), t\ge 0:\, A^{-|\alpha|}\norm{\sqrt{\opR_f(t)}h}^2 \le \norm{\sqrt{\opR_2}h}^2 \le A^{|\alpha|} \norm{\sqrt{\opR_f(t)}h}^2.
\]
We are thus able to reduce the calculation of the leading order energy loss of \eqref{eq:abstract system nonlinear} in the short-time limit to the case $\sigma(f) = 1$.
It is then possible to use the modal decomposition of $\opJ$. Since the operator of multiplication by $v$ on $L^2(\RR^d)$ is unbounded, a class of unbounded $\opR_2$ choices is considered here and since we obtain a Taylor expansion up to third order with fourth order remainder in our final result, all of our improvements for the transfer of short-time asymptotics under modal decompositions are necessary here. An instance of the class of nonlinear BGK-type models studied here has been considered in \cite{evans2026class}. Besides well-posedness and the macroscopic limit, the long-time decay of the rescaled equation with a bounded instance of $\opR_2$,
\[
\partial_t f = \frac{1}{\delta} \opJ f - \frac{1}{\delta^2} \sigma(f)\opR_2f, \quad f(t=0) = f_0
\]
was studied there for $\delta < \delta_0$ with some $0 < \delta_0 < 1$ for initial conditions $f_0$ with $\int_{\TT^d} \int_{\RR^d} f_0(\zeta, v) \dd v \dd \zeta = 1$. We also obtain long-time estimates for the more general class considered here.

\noindent
\textbf{Notation:} All Hilbert spaces are complex, with inner products conjugate-linear
in the first argument and linear in the second. The inner product and norm on a Hilbert space $\HH$ are denoted by $\langle \cdot, \cdot\rangle$ and $\norm{\cdot}$, respectively and $\norm{\cdot}$ also denotes the operator norm on the bounded operators $\BB(\HH)$ on $\HH$. Furthermore,  $\Id$ denotes the identity operator. A contraction semigroup $(\opT(t))_{t\ge 0}$ is a strongly continuous operator semigroup with $\|\opT(t)\| \le 1$ for all $t\ge0$.
Operators are always assumed to be densely defined.
For an operator $\opB$,
we write $\DD(\opB)$, $\opB^*$ and $\mathrm{spec}(\opB)$ for its domain,
adjoint and spectrum, respectively. Such an operator $\opB$ is called accretive if $\Re \langle  x,\opB x\rangle \ge 0$ for all $x \in \DD(\opB)$ and
coercive if $\Re \langle  x,\opB x\rangle \ge c \|x\|^2$ for some $c>0$ independent of $x \in \DD(\opB)$.
A closed and densely defined operator $\opB$ is called maximally dissipative if $-\opB$ is accretive and $\Ran(\Id - \opB) = \HH$. In this case, it is the generator of a contraction semigroup by the Lumer-Phillips theorem \cite{engel2000one}. If $\opR$ is a self-adjoint accretive operator, we let $\sqrt{\opR}$ denote its self-adjoint square root which satisfies
\[
\forall x\in \DD(\opR):\, \ip{x}{\opR x} = \norm{\sqrt{\opR}x}^2.
\]

We set $\TT^d := \RR^d / (2\pi \mathbb{Z}^d)$ and let $\mathrm{d}\zeta$ denote the measure defined by integration \[\int_{\TT^d} \rho(\zeta)\dd\zeta := \frac{1}{(2\pi)^d} \int_{[0, 2\pi]^d} \tilde\rho(\xi)\dd \lambda(\xi)\] where $\tilde \rho$ is the $2\pi$-periodic function which $\rho$ represents and $\lambda$ is the Lebesgue measure on $[0, 2\pi]^d$. On $\RR^d$, we write $\dd\zeta, \dd v$ and $\dd w$ for the Lebesgue measure.
Given a Hilbert space $\HH$ and a function $g:[0, \tau] \to \HH$ with $\tau > 0$ and $a \ge 0$, we write $g(t) = \smallO(t^a)$ if $\lim\limits_{t \to 0_+}\frac{g(t)}{t^a} = 0$, $g(t) = \bigO(t^a)$ if $\limsup\limits_{t \to 0_+}\frac{\|g(t)\|}{t^a} < \infty$
and $g(t)=\Theta(t^a)$ if both $\limsup\limits_{t \to 0_+} \frac{\|g(t)\|}{t^a} < \infty$ and $\limsup\limits_{t \to 0_+} \frac{t^a}{\|g(t)\|} < \infty$.
Given $\beta \in \RR$, we use the floor and ceiling functions
\[
\lceil \beta \rceil = \inf\{k \in \mathbb Z\,|\, \beta \le k\}, \quad \lfloor \beta \rfloor = \sup\{k \in \mathbb Z\,|\, \beta \ge k\}.
\]

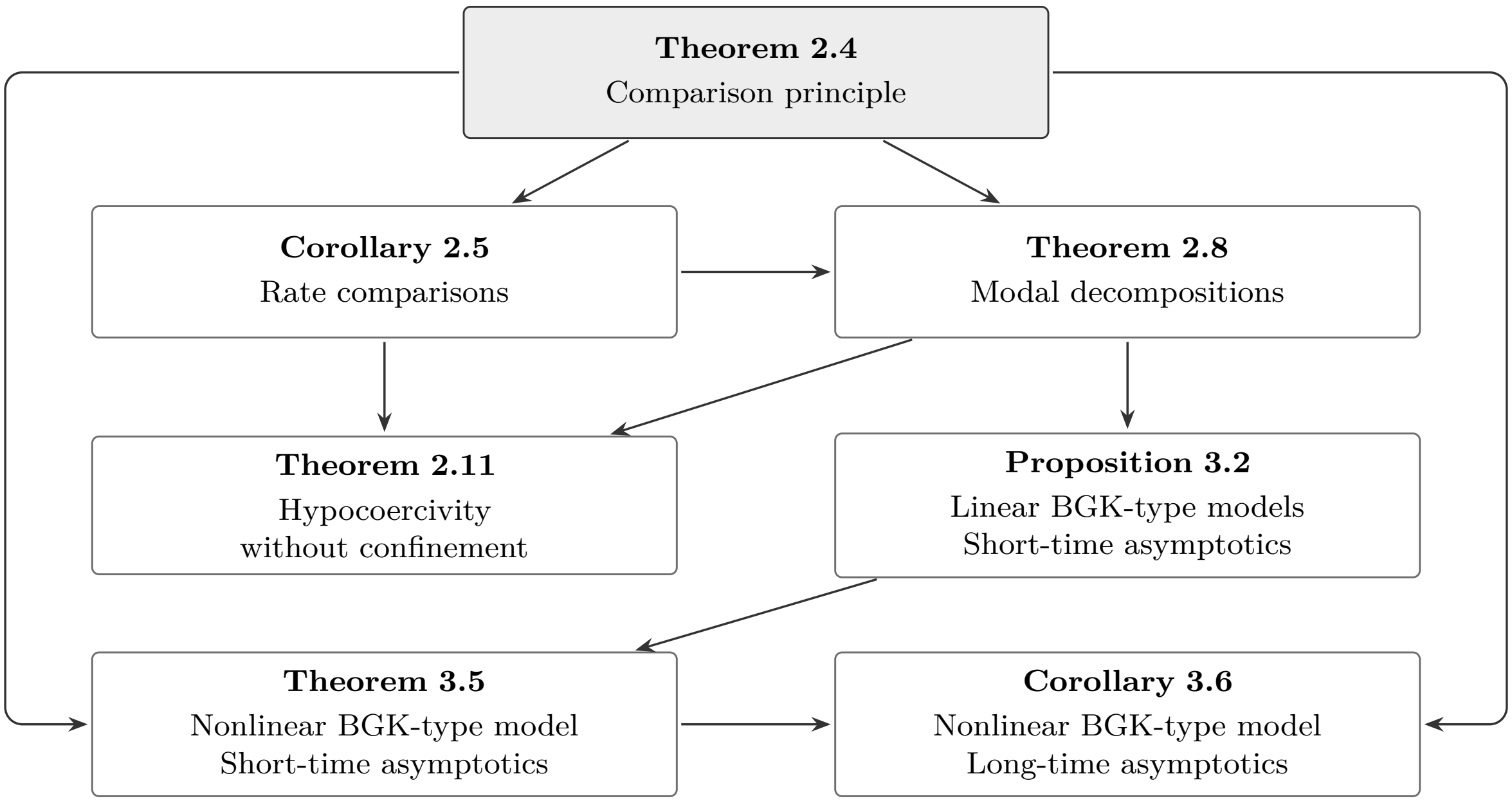
\begin{figure}[htbp]
\centering
\begin{tikzpicture}[
  x=\linewidth, y=1cm,
  result/.style={
    draw=black!57, fill=white, line width=.55pt, rounded corners=2pt,
    text width=.36\linewidth, align=center, inner xsep=4pt, inner ysep=5pt,
    minimum height=13.5mm, outer sep=.3pt, font=\footnotesize
  },
  uses/.style={-{Stealth[length=2mm,width=1.5mm]}, draw=black!80,
    line width=.65pt, shorten <=1pt, shorten >=1pt},
  rail/.style={uses,rounded corners=5pt},
  frequency/.style={font=\scriptsize,inner sep=1pt}
]
  \node[result,fill=black!7,draw=black!80] (comparison) at (.50,0)
    {\textbf{\Cref{prop:damping-comparison}}\\[2pt]Comparison principle};
  \node[result] (rates) at (.26,-2.05)
    {\textbf{\Cref{cor: decay comparison}}\\[2pt]Rate comparisons};
  \node[result] (modal) at (.74,-2.05)
    {\textbf{\Cref{thm:modal}}\\[2pt]Modal decompositions};
  \node[result] (unconfined) at (.26,-4.45)
    {\textbf{\Cref{thm:no conf}}\\[2pt]Hypocoercivity\\without confinement};
  \node[result] (linear) at (.74,-4.45)
    {\textbf{\Cref{thm:lorentzconstant}}\\[2pt]Linear BGK-type models\\Short-time asymptotics};
  \node[result] (short) at (.26,-6.70)
    {\textbf{\Cref{thm:bgknonlinear}}\\[2pt]Nonlinear BGK-type model\\Short-time asymptotics};
  \node[result] (long) at (.74,-6.70)
    {\textbf{\Cref{cor:long-time}}\\[2pt]Nonlinear BGK-type model\\Long-time asymptotics};

  \draw[uses] (comparison) -- (rates);
  \draw[uses] (comparison) -- (modal);
  \draw[uses] (rates) -- (modal);
  \draw[uses] (rates) -- node[frequency,left=2pt] {} (unconfined);
  \draw[uses] (modal) -- node[frequency,above=1pt,sloped] {} (unconfined);
  \draw[uses] (modal) -- (linear);
  \draw[uses] (linear) -- (short);
  \draw[uses] (short) -- (long);
  \draw[rail] (comparison.west) -- (.015,0) |- (short.west);
  \draw[rail] (comparison.east) -- (.985,0) |- (long.east);
\end{tikzpicture}
\caption{Dependencies among our results. An arrow indicates that a result is used in another one.}
\label{fig:dependencies}
\end{figure}

\noindent
\textbf{Structure of the paper:}
Figure~\ref{fig:dependencies} shows how the results depend on one another.
We start with a control-theoretic setup in Section~\ref{sec:intro-framework}.
The comparison principle in Subsection~\ref{sec:comp} implies our basic result about rate comparisons for \eqref{eq:long-time intro}, \eqref{eq:long-time intro poly} and \eqref{eq:short-time intro theta} and our result about modal decompositions in Subsection~\ref{sec:modal}. It also provides an alternative route to hypocoercivity without confinement compared to the literature on this topic \cite{bouin2020hypocoercivity} which we consider in Subsection~\ref{sec:no-conf}.
These results are then applied to BGK-type models in Section~\ref{sec:bgk models}.
We start by considering linear equations  in Subsection~\ref{sec:lorentz}.
Starting with a calculation for the lowest non-zero Fourier mode of linear BGK-type models with constant relaxation rate, we obtain estimates for all higher modes using the main result about modal decompositions. The comparison principle can then be used to transfer this result to non-constant and even state-dependent relaxation rates.
In Subsection~\ref{sec:nonlinearproof}, we prove short-time estimates for a nonlinear BGK-type model which is the main application in this paper.
The long-time asymptotics are then deduced by iterating short-time estimates.

\section{Hypocoercivity via comparison principles and modal decompositions}\label{sec:intro-framework}
In this section, we introduce our control-theoretic hypocoercivity framework.
Our framework is based on the comparison of energy lost in two different systems. The following terminology will be useful in this context.
\begin{definition}
    Let $(\opT(t))_{t\ge 0}$ be a contraction semigroup on a Hilbert space $\HH$. Then, given $t\ge 0$, $\opG_t = \frac{1}{2} (\Id - \opT(t)^*\opT(t)) \in \BB(\HH)$ is called the \emph{hypocoercivity Gramian} of $(\opT(t))_{t\ge 0}$.
\end{definition}
Given a contraction semigroup $(\opT(t))_{t\ge 0}$, it holds that $\norm{\opT(t) x}^2 = \norm{x}^2 - 2 \langle x, \opG_t x\rangle$. This means that the hypocoercivity Gramian $\opG_t$ measures how much the energy decreases under the semigroup dynamics for different initial conditions $x \in \HH$.
If $(\opT(t))_{t \ge 0}$ is generated by $\opJ - \opR$ with domain $\DD(\opJ - \opR) = \DD(\opJ) \cap \DD(\opR)$ where $\opJ$ is a closed skew-symmetric operator and $\opR$ an accretive closed symmetric operator, then it holds that 
\[
\opG_tx = \int_0^t \opT(s)^* \opR \opT(s)x\dd s
\] 
for $x \in \DD(\opJ) \cap \DD(\opR)$ understood as a Bochner integral in $\HH$. The proof of this identity is based on the fact that by the closed graph theorem, $\opR$ restricts to a bounded operator from $\DD(\opJ) \cap \DD(\opR)$ equipped with the norm $\|\cdot\| + \|(\opJ - \opR) \cdot\|$ to $\HH$. In particular, any solution $x$ with $x(0)=x_0 \in \DD(\opJ) \cap \DD(\opR)$ satisfies for all $t\geq 0$
\[
\norm{x(t)}^2 = \norm{x_0}^2 - 2 \int_0^t \langle x(s), \opR x(s) \rangle \dd s = \norm{x_0}^2 -2 \underbrace{\langle x_0, \opG_t x_0\rangle}_{\norm{\sqrt{\opG_t}x_0}^2}.
\]

\subsection{The comparison principle}\label{sec:comp}
This section is devoted to a transfer property which we call the \emph{comparison principle} of degenerately dissipative systems that is the starting point of our theory. The following simple example already isolates the phenomenon.

\begin{example}
    Consider matrices $\opJ = \begin{pmatrix}
    0 & \ii \\
    \ii & 0
    \end{pmatrix}$ and $\opR_1 = \begin{pmatrix}
        1 & 0 \\
        0 & 0
    \end{pmatrix}$. Note that $\opJ$ is skew-adjoint and that $\opR_1$ is positive semidefinite but not positive definite. Hence \[\dot{x}(t) = (\opJ-\opR_2(\sigma)) x(t)\] with $\opR_2(\sigma) = \sigma \opR_1$ is a degenerately dissipative system for any $\sigma > 0$.
    By Theorem~2.7 in \cite{achleitner2023short} or by directly solving the equation for $x(t)$, it holds that
    \[
    \norm{\mathrm{e}^{(\opJ - \opR_2(\sigma))t}}^2 = 1 - 2 \inf \mathrm{spec}( \opG_{\sigma, t}) =1 - \frac{\sigma}{6} t^3 + \mathcal{O}(t^4),\quad t \to 0_+.
    \]
    In particular, 
    \begin{equation}\label{eq:moti comp}
       \inf \, \mathrm{spec} (\opG_{1, t}) \le (1 + \mathcal{O}(t))  \inf \, \mathrm{spec}(\opG_{\sigma, t}), \quad t \to 0_+
    \end{equation}
    for $\sigma \ge 1$ where $\opG_{\sigma, t}$ is the hypocoercivity Gramian of $(\mathrm{e}^{(\opJ - \opR_2(\sigma))t})_{t\ge 0}$. It is tempting to develop a short-time comparison theory for degenerately dissipative systems based on \eqref{eq:moti comp}. This statement does, in fact, hold when $\opJ$ is replaced by a skew-adjoint operator and $\opR_1$ by a bounded self-adjoint accretive operator which follows from Lemma~3.3 in \cite{paunonen2019asymptotics}.
    However, the statement \eqref{eq:moti comp} does not capture an important phenomenon known as over- and underdamping.
    Indeed, $\norm{\mathrm{e}^{(\opJ - \opR_2(\sigma))t}} \to 1$ uniformly for $t \in [0, 1]$ as $\sigma \to \infty$ which can be seen by explicitly calculating the eigenvalues of $\opJ - \opR_2(\sigma)$.
    This means that the relative $\mathcal{O}(t)$ in \eqref{eq:moti comp} can only be controlled on smaller and smaller time scales as $\sigma \to \infty$. Hence \eqref{eq:moti comp} might not be a good starting point if we consider an unbounded $\opR_1$. More importantly, it also means that \eqref{eq:moti comp} is not useful if one is interested in quantitative statements about the long-time behavior. The comparison principle formulated below provides an alternative approach. If for some $A > 1$, it holds that
    \[
    A^{-1} \opR_2(\sigma) \le \opR_1 \le A \opR_2(\sigma),
    \]
    the comparison principle will imply that
    \[
    \forall x\in \mathbb{C}^2, t\ge 0:\, A^{-1} \norm{\sqrt{\opG_{\sigma, t}}x}^2 \le \norm{\sqrt{\opG_{1, t}}x}^2 \le A \norm{\sqrt{\opG_{\sigma, t}}x}^2.
    \]
    \end{example}

We will formulate the comparison principle with time-dependent $\opR_1, \opR_2$. This more general formulation allows us to apply our results also to certain classes of nonlinear PDEs considered in Section~\ref{sec:bgk models}.

Let $\tau>0$, $\HH$ a Hilbert space and
$\opJ:\DD(\opJ)\subset\HH\to\HH$ be a closed skew-symmetric operator.
For $j=1,2$, let $\opR_j(t)$ be closed symmetric accretive
operators with domain
$\DD(\opR_1(t))=\DD(\opR_2(t))=\DD$ independent of $0<t<\tau$.
We consider given solutions $x_j\in C([0,\tau];\HH)$ of
\begin{equation}\label{eq:twoclosedloop2}
    \dot x_j(t)=(\opJ-\opR_j(t))x_j(t),
    \qquad x_j(0)=x_0,\qquad j=1,2
\end{equation}
with $x_j(t)\in\DD$ for almost every
$t\in(0,\tau)$. We require
\begin{equation}\label{eq:strongly measurable}
    \begin{split}
        &\text{$t\mapsto\opR_i(t) x_j(t)$ strongly measurable,}\quad\text{$\int_0^\tau \norm{\opR_i(t) x_j(t)}\dd t < \infty$, $i, j \in \{1, 2\}$.}
    \end{split}
\end{equation}
Formally, the solutions $x_j$ of \eqref{eq:twoclosedloop2} satisfy
\begin{equation}\label{eq:comparison-energy}
 \norm{x_j(t)}^2
 =\norm{x_0}^2-2\int_0^t \ip{x_j(s)}{{\opR_j(s)}x_j(s)}\dd s,
 \qquad j=1,2,
\end{equation}
and 
\begin{equation}\label{eq:comparison-mixed-energy}
\begin{aligned}
 \Rea\ip{x_1(t)}{x_2(t)}
 &=\norm{x_0}^2-\int_0^t
 \Rea\ip{x_1(s)}{(\opR_1(s)+\opR_2(s))x_2(s)}\dd s,
\end{aligned}
\end{equation}
for almost every $0\le t\le \tau$. To avoid well-posedness issues for \eqref{eq:twoclosedloop2}, we will only use \eqref{eq:strongly measurable} -- \eqref{eq:comparison-mixed-energy} in the subsequent calculations.
However, if the dissipative parts do not depend on $t$, the situation simplifies.
\begin{remark}\label{rem:awkward remark}
    Suppose that $\opJ$ is a closed skew-symmetric operator and that $\opR_j$ for $j\in \{1, 2\}$ are closed symmetric accretive operators on a Hilbert space $\HH$ with $\DD(\opR_1) = \DD(\opR_2)$. Furthermore, assume that $\opJ - \opR_j$ generates a semigroup $(\opT_j(t))_{t\ge0}$ for $j \in \{1, 2\}$. Then \eqref{eq:strongly measurable} -- \eqref{eq:comparison-mixed-energy} hold for $x_j(t) = \opT_j(t)x_0$ for all $x_0 \in \DD(\opJ) \cap \DD(\opR_j)$.

    Indeed, it suffices to prove \eqref{eq:strongly measurable}, \eqref{eq:comparison-energy} and \eqref{eq:comparison-mixed-energy} then follows from differentiating $\norm{\opT_j(t)x_0}^2$ and $\ip{\opT_1(t) x_0}{\opT_2(t)x_0}$. 
    Note that for $t \ge 0$,
    $x_j(t)$ lies in $\DD(\opJ)\cap\DD(\opR_j)$ and that $x_j:[0, \infty) \to \DD(\opJ) \cap \DD(\opR_j)$ is
    continuous with respect to the graph norm $\|\cdot \| + \|( \opJ - \opR_j)\cdot\|$.
    Moreover if $x_n \to x$ in $\DD(\opJ) \cap \DD(\opR_j)$ in the graph norm and $\opR_j x_n \to y \in \HH$, then $x_n \to x$ in $\|\cdot\|$ and hence $\opR_j x = y$ since $\opR_j$ is closed. By the closed graph theorem $\opR_j$ is bounded as an operator from $\DD(\opJ)\cap\DD(\opR_j)$ equipped with the graph norm into $\HH$. But then \eqref{eq:strongly measurable} holds.
\end{remark}

We now turn our attention to the so-called comparison principle. The proof of the following theorem was discovered with the help of generative AI tools.
\begin{theorem}\label{prop:damping-comparison}
Let $\tau>0$ and let 
$\opJ:\DD(\opJ)\subset\HH\to\HH$ be a closed skew-symmetric operator in a Hilbert space  $\HH$.
For $j=1,2$, let $\opR_j(t)$, $0\le t\le\tau$, be accretive closed symmetric
operators in $\HH$ with domain
\[\DD(\opR_1(t))=\DD(\opR_2(t))=\DD\] independent of $t$.
Suppose that there is $A\ge1$ such that
\begin{equation}\label{eq:comparison-form-bounds}
 \forall x \in \DD:\,  A^{-1}\ip{x}{{\opR_1(t)}x} \le\ip{x}{{\opR_2(t)}x}\le A \ip{x}{{\opR_1(t)}x}
\end{equation}
holds for almost all $t\in(0,\tau)$.
Suppose that $x_j \in C([0, \tau]; \HH)$ with $x_j(t) \in \DD$ satisfy
\eqref{eq:strongly measurable}--\eqref{eq:comparison-mixed-energy}
for almost every $t\in (0, \tau)$ and $x_1(0) = x_2(0)$, then
it holds that
\begin{equation}\label{eq:comparison-dissipation}
\begin{split}
     \frac1A \int_0^t \ip{x_1(s)}{{\opR_1(s)} x_1(s)} \, \mathrm{d}s
    &\le \int_0^t \ip{x_2(s)}{{\opR_2(s)} x_2(s)} \, \mathrm{d}s \le A \int_0^t \ip{x_1(s)}{{\opR_1(s)} x_1(s)} \, \mathrm{d}s
\end{split}
\end{equation}
for every $0\le t\le\tau$.
\end{theorem}

\begin{proof}
We consider the mapping 
\begin{align}
\label{eq:dasistnorm}
t\mapsto\norm{x_1(t)-x_2(t)}^2=\norm{x_1(t)}^2+\norm{x_2(t)}^2
  -2\Rea\ip{x_1(t)}{x_2(t)},
\end{align}
which is absolutely continuous, as we see from the expression on the right-hand side of~\eqref{eq:dasistnorm} and the assumptions \eqref{eq:comparison-energy} and \eqref{eq:comparison-mixed-energy}. Differentiating the expression on the left-hand side in \eqref{eq:dasistnorm} 
and using \eqref{eq:comparison-energy} and \eqref{eq:comparison-mixed-energy}
yields, for almost all $t\in(0,\tau)$,
\begin{equation}\label{eq:comparison-difference-energy}
\begin{split}
 \frac{\mathrm d}{\mathrm dt}\norm{x_1(t)-x_2(t)}^2 
 &=-2\frac{\mathrm d}{\mathrm dt}
   \biggl(\int_0^t \ip{x_1(s)}{{\opR_1(s)}x_1(s)}\dd s +\int_0^t \ip{x_2(s)}{{\opR_2(s)}x_2(s)}\dd s\biggr)\\
   &\quad +2\Rea\ip{x_1(t)}{(\opR_1(t)+\opR_2(t))x_2(t)}\\
 &=-2\ip{x_1(t)}{\opR_1(t)x_1(t)}
   -2\ip{x_2(t)}{\opR_2(t) x_2(t)}\\
   &\quad+2\Rea\ip{x_1(t)}{(\opR_1(t)+\opR_2(t))x_2(t)}.
\end{split}
\end{equation}
If $A=1$, the form bounds imply $\opR_1(t)=\opR_2(t)$ almost
 everywhere and \eqref{eq:comparison-difference-energy} becomes
\[
 \frac{\mathrm d}{\mathrm dt}\norm{x_1(t)-x_2(t)}^2
 =-2\ip{x_1(t)-x_2(t)}{\opR_1(t)(x_1(t)-x_2(t))}\le0.
\]
Since $x_1(0)=x_2(0)$, the two solutions agree and the claim follows. We may therefore assume $A>1$. 
We multiply \eqref{eq:comparison-difference-energy} by $-A(A-1)$ and add 
\[ 
(A-1)^2\left( A\ip{x_2(t)}{{\opR_2(t)}x_2(t)} -\ip{x_1(t)}{{\opR_1(t)}x_1(t)} \right).
\] 
Collecting the terms involving $\opR_1(t)$ and $\opR_2(t)$, we obtain 
\begin{equation}
\label{eq:comparison-rearrangement}
\begin{aligned} 
& (A-1)^2\frac{\mathrm d}{\mathrm dt} \left( A\int_0^t \ip{x_2(s)}{{\opR_2(s)}x_2(s)} \,\dd s -\int_0^t \ip{x_1(s)}{{\opR_1(s)}x_1(s)} \,\dd s \right)\\ &\quad -A(A-1)\frac{\mathrm d}{\mathrm dt} \norm{x_1(t)-x_2(t)}^2\\ &=\bigl(2A(A-1)-(A-1)^2\bigr) \ip{x_1(t)}{{\opR_1(t)}x_1(t)}\\ &\quad +\bigl(2A(A-1)+A(A-1)^2\bigr) \ip{x_2(t)}{{\opR_2(t)}x_2(t)}\\ &\quad -2A(A-1)\Rea\ip{x_1(t)} {(\opR_1(t)+\opR_2(t))x_2(t)}\\ &=(A^2-1)\ip{x_1(t)}{\opR_1(t)x_1(t)}\\ &\quad +A(A^2-1)\ip{x_2(t)}{\opR_2(t)x_2(t)}\\ &\quad -2A(A-1)\Rea\ip{x_1(t)} {(\opR_1(t)+\opR_2(t))x_2(t)}, 
\end{aligned}
\end{equation}
where we used
\[ 
\begin{aligned} 2A(A-1)-(A-1)^2 &= A^2-1,\\ 2A(A-1)+A(A-1)^2 &= A(A^2-1).
\end{aligned} 
\]

For $x \in \DD$, we get
\begin{align*}
 (A^2-1)\opR_1(t)x
 &=\bigl(A\opR_2(t)-\opR_1(t)\bigr)x
   +A\bigl(A\opR_1(t)-\opR_2(t)\bigr)x,\\
 A(A^2-1)\opR_2(t)x
 &=A^2\bigl(A\opR_2(t)-\opR_1(t)\bigr)x
   +A\bigl(A\opR_1(t)-\opR_2(t)\bigr)x,\\
 (A-1)(\opR_1(t)+\opR_2(t))x
 &=\bigl(A\opR_2(t)-\opR_1(t)\bigr)x
   +\bigl(A\opR_1(t)-\opR_2(t)\bigr)x.
\end{align*}
Substituting these decompositions into the right-hand side of
\eqref{eq:comparison-rearrangement} and collecting the terms gives
\begin{equation}\label{eq:comparison-completing-squares}
\begin{aligned}
 &\ip{x_1(t)-Ax_2(t)}
       {(A\opR_2(t)-\opR_1(t))(x_1(t)-Ax_2(t))}\\
 &\quad+A\ip{x_1(t)-x_2(t)}
       {(A\opR_1(t)-\opR_2(t))(x_1(t)-x_2(t))}\\
 &=\ip{x_1(t)}{(A\opR_2(t)-\opR_1(t))x_1(t)}
   +A^2\ip{x_2(t)}{(A\opR_2(t)-\opR_1(t))x_2(t)}\\
 &\quad-2A\Rea\ip{x_1(t)}{(A\opR_2(t)-\opR_1(t))x_2(t)}\\
 &\quad+A\ip{x_1(t)}{(A\opR_1(t)-\opR_2(t))x_1(t)}
   +A\ip{x_2(t)}{(A\opR_1(t)-\opR_2(t))x_2(t)}\\
 &\quad-2A\Rea\ip{x_1(t)}{(A\opR_1(t)-\opR_2(t))x_2(t)}\\
 &=(A^2-1)\ip{x_1(t)}{\opR_1(t)x_1(t)}
   +A(A^2-1)\ip{x_2(t)}{\opR_2(t)x_2(t)}\\
 &\quad-2A(A-1)
       \Rea\ip{x_1(t)}{(\opR_1(t)+\opR_2(t))x_2(t)}.
\end{aligned}
\end{equation}

All terms are integrable by \eqref{eq:strongly measurable} and the
boundedness of the continuous functions $x_1,x_2$ on $[0,\tau]$.
Integrating \eqref{eq:comparison-rearrangement}, using
\eqref{eq:comparison-completing-squares} and $x_1(0)=x_2(0)$, therefore yields the identity
\begin{equation}\label{eq:comparison-three-squares}
\begin{aligned}
 &(A-1)^2\Bigl(
 A\int_0^t \ip{x_2(s)}{{\opR_2(s)}x_2(s)}\dd s-\int_0^t \ip{x_1(s)}{{\opR_1(s)}x_1(s)}\dd s\Bigr)\\
 &\quad=A(A-1)\norm{x_1(t)-x_2(t)}^2\\
 &\qquad+\int_0^t
 \ip{x_1(s)-Ax_2(s)}
    {(A\opR_2(s)-\opR_1(s))(x_1(s)-Ax_2(s))}\dd s\\
 &\qquad+A\int_0^t
 \ip{x_1(s)-x_2(s)}
    {(A\opR_1(s)-\opR_2(s))(x_1(s)-x_2(s))}\dd s\\
    &\quad\geq 0,
\end{aligned}
\end{equation}
where we use the accretivity of $A\opR_2(t)-\opR_1(t)$ and
$A\opR_1(t)-\opR_2(t)$ in the last estimate.
Dividing by $(A-1)^2$ yields the lower bound in \eqref{eq:comparison-dissipation}. The upper bound in \eqref{eq:comparison-dissipation} follows from interchanging the roles of $\opR_1$ and $\opR_2$.
\end{proof}

\cref{prop:damping-comparison} is useful to study the long- and short-time behavior of degenerately dissipative systems.
Our next corollary immediately yields that uniform and non-uniform long-time and short-time bounds on one such system transfer  quantitatively to that of another system if the damping of both has a comparable size.

\begin{corollary}\label{cor: decay comparison}
    Suppose that $\opJ$ is a closed skew-symmetric operator and that $\opR_j$ for $j\in \{1, 2\}$ are 
    closed symmetric accretive operators on a Hilbert space $\HH$. Assume furthermore $\DD:=\DD(\opR_1) = \DD(\opR_2)$ and that there is $A > 1$ such that \[
    \forall x\in \DD:\, A^{-1} \langle x, \opR_1 x\rangle \le \langle x, \opR_2 x \rangle \le A \langle x, \opR_1 x\rangle.
    \]
    Suppose also that a semigroup $(\opT_j(t))_{t\ge 0}$ is generated by $\opJ - \opR_j$ for $j \in \{1, 2\}$. Then the following assertions hold.
    \begin{itemize}
        \item [\textup{(a)}] If for some $C\ge 1, \kappa > 0$, $\norm{\opT_2(t)} \le C \mathrm{e}^{-\kappa t}$ holds for all $t\ge 0$, then \begin{equation}\label{eq:long time comp eq}
            \|\opT_1(t)\| \le \tilde C_A \mathrm{e}^{-\frac{\kappa}{2A} \ell(C) t}
        \end{equation}
        with a continuous function $\ell:[1, \infty) \to (0, 1]$ given by 
        \begin{align}
            \label{def:ell_C_C_A}
                    \ell(C) := \begin{cases}             \frac{C^2 - 1}{2 C^2 \log C}\quad \text{if $C > 1$} \\  1\quad \text{if $C = 1$}   \end{cases}\quad  \text{and}\quad  \tilde C_A := \mathrm{e}^{\frac{C^2 - 1}{2A C^2}}.
        \end{align}
        \item [\textup{(b)}] For any $\gamma > 0$, the statement
        \begin{equation}\label{eq:polynomial}
            \begin{split}
                \exists K > 0:\, \forall x\in &\DD(\opJ) \cap \DD(\opR_j), t\ge 0:\\
                &\|\opT_j(t)x\|^2 \le K (1 + t)^{-2\gamma} (\|x\|^2 + \|(\opJ - \opR_j)x\|^2)
            \end{split}
        \end{equation}
        holds for $j = 1$ if and only if it holds for $j=2$.
        \item [\textup{(c)}] Suppose that, for some $a, c_1, c_2 > 0$ and $g_1(t), g_2(t) = \smallO(t^a)$ as $t \to 0_+$, it holds
        \begin{equation}\label{eq:short comp ass}
              \begin{split}
                 1 - c_1 t^a + g_1(t)\le\norm{\opT_2(t)}^2 \le 1 - c_2 t^a + g_2(t)
              \end{split}
        \end{equation}
        Then we also have 
        \begin{equation}\label{eq:short comp conc}
             \begin{split}
                 1 - A (c_1 t^a - g_1(t))\le\norm{\opT_1(t)}^2 \le 1 - A^{-1} (c_2 t^a - g_2(t))
              \end{split}
        \end{equation}
        The same claim holds with all $\smallO(t^a)$ replaced by $\mathcal{O}(t^{a+1})$.
    \end{itemize}
\end{corollary}
\begin{proof}
    \emph{Proof of \textup{(a)}:} \cref{prop:damping-comparison} implies that for all $t\ge0$,
    \begin{equation}\label{eq:the trick}
        \|\opT_1(t)\|^2 \le \bigl(   1 -  A^{-1} + A^{-1} C^2\mathrm{e}^{-2 \kappa t}  \bigr).
    \end{equation}
    It suffices to prove the claim for $C>1$. Set $s = 2\frac{\log C}{\kappa}$ and $t = n s + r$ for $n \in \mathbb{N}_0$, $0 \le r < s$.
    It follows that $C^2 \mathrm{e}^{-2\kappa s} = \mathrm{e}^{-\kappa s}$, hence \eqref{eq:the trick} implies
    \begin{equation}\label{eq:the trick s}
        \|\opT_1(s)\|^2 \le \bigl(   1 -  A^{-1} + A^{-1}\mathrm{e}^{- \kappa s}  \bigr).
    \end{equation} From \eqref{eq:the trick s} and $\mathrm{e}^{-\kappa s} = C^{-2}$, we obtain that
    \begin{align*}
        \|\opT_1(t)\|^2 \le \|\opT_1(n s)\|^2 &\le \bigl(   1 -  A^{-1} + A^{-1}\mathrm{e}^{- \kappa s}  \bigr)^n  \le \mathrm{e}^{-n A^{-1} (1 - \mathrm{e}^{-\kappa s})} = \mathrm{e}^{-n \frac{C^2 - 1}{A C^2}}.
    \end{align*}
    Using that $n \ge \frac{t}{s} - 1$, it follows that
    \begin{align*}
        \|\opT_1(t)\| &\le \mathrm{e}^{-n \frac{C^2 - 1}{2A C^2}} 
        \le \tilde C_A\ \mathrm{e}^{-\frac{\kappa}{2A}  \ell(C) t }
    \end{align*}
    which implies \eqref{eq:long time comp eq} and hence \textup{(a)} since $\lim\limits_{C \to 1_+} \ell(C) = 1$ follows from L'Hôpital's rule.
    
    \noindent
    \emph{Proof of \textup{(b)}:} Since $\DD(\opJ) \cap \DD(\opR_1) = \DD(\opJ) \cap \DD(\opR_2)$ and by the closed graph theorem, there is $L > 0$ such that
    \[
    \norm{x_0} + \norm{(\opJ - \opR_2)x_0} \le L (\norm{x_0} + \norm{(\opJ - \opR_1)x_0})
    \]
    for all $x \in \DD(\opJ) \cap \DD(\opR_1)$. It then follows that there is $L>0$ such that for all $t\ge 0$,
    \[
    \norm{\opT_1(t) x_0} + \norm{(\opJ - \opR_2)\opT_1(t)x_0} \le L (\norm{x_0} + \norm{(\opJ - \opR_1)x_0})
    \]
    where we used that $\norm{\opT_1(t)} \le 1$ and that $\opT_1(t)$ commutes with $\opJ - \opR_1$.
    It suffices to prove that if \eqref{eq:polynomial} holds for $j=2$, then it holds for $j=1$.
    Assume that \eqref{eq:polynomial} holds for $j=2$ and applying \cref{prop:damping-comparison}, we get
    \begin{equation}\label{eq:trick poly}
        \norm{\opT_1(t) x_0}^2 \le (1 - A^{-1}) \|x_0\|^2 + A^{-1} K (1 + t)^{-2\gamma} (\|x_0\| + \|(\opJ - \opR_2)x_0\|)^2
    \end{equation}
    for all $t \ge 0$. Applying \eqref{eq:trick poly} with $\opT_1(t)x_0$ and $(\beta - 1)t$ in place for $x_0$ and $t$, respectively, we get
    \begin{equation}\label{eq:poly trick 2t}
        \begin{split}
        &\norm{\opT_1(\beta t) x_0}^2 \le (1 - A^{-1}) \|\opT_1(t)x_0\|^2 \\
        &\quad+2 A^{-1} K L^2 (1 + (\beta-1) t)^{-2\gamma} (\|x_0\|^2 + \|(\opJ - \opR_1)x_0\|^2)
    \end{split}
    \end{equation}
    for $\beta > 1$.
    By homogeneity, we may assume that \[2A^{-1} K L^2 (\|x_0\|^2 + \|(\opJ - \opR_1)x_0\|^2) = 1.\] Setting $q := 1 - A^{-1} < 1$, multiplying by $(1+\beta t)^{2\gamma}$ and taking the supremum over $0 \le t \le \beta^{-1} \tau$ for $\tau > 0$, we get
    \begin{equation}\label{eq:beta trick}
        \begin{split}
            &\sup\limits_{0 \le t\le  \tau} \bigl((1 +  t)^{2\gamma}\norm{\opT_1( t) x_0}^2\bigr) \\ &\quad\le  \sup\limits_{0 \le t\le \beta^{-1} \tau} \bigl(q(1+\beta t)^{2\gamma}\norm{\opT_1(t) x_0}^2 + (1+ \beta t)^{2\gamma}(1 + (\beta-1) t)^{-2\gamma}\bigr) \\
            &\quad \le q \sup\limits_{0 \le t\le  \tau} \bigl((1+\beta t)^{2\gamma}
            \norm{\opT_1(t) x_0}^2 \bigr) + \tilde K
        \end{split}
    \end{equation} for a suitable $\tilde K > 0$.
    Choosing $\beta$ sufficiently close to $1$ such that \[
   \forall t\ge 0:\, (1 +  t)^{2\gamma} \ge \sqrt{q} (1+\beta t)^{2\gamma}. 
    \]
    Then \eqref{eq:beta trick} yields 
    \begin{align*}
        \sup\limits_{0 \le t\le  \tau} \bigl((1 +  t)^{2\gamma}\norm{\opT_1( t) x_0}^2\bigr) \le \frac{\tilde K}{1-\sqrt{q}}
    \end{align*}
    which implies the claim.

    \noindent
    \emph{Proof of \textup{(c)}:}
    Apply \Cref{prop:damping-comparison} to get
    \begin{equation}\label{eq:comp applied simple}
        A^{-1}\bigl(1 - \|\opT_1(t)\|^2\bigr)
     \le \bigl(1 - \|\opT_2(t)\|^2\bigr)
     \le A\bigl(1 - \|\opT_1(t)\|^2\bigr)
    \end{equation}
    where we used $\|\opT_j(t)x_0\|^2 = \norm{x_0}^2 - 2 \int_0^t \ip{\opT_j(s) x_0}{\opR_j \opT_j(s) x_0} \dd s$ for $x_0 \in \DD(\opJ)\cap\DD$ and the density of $\DD(\opJ) \cap \DD$ in $\HH$. The claim now follows from \eqref{eq:comp applied simple}.
\end{proof}

We will use the following remark to check the assumptions of \cref{prop:damping-comparison} in our applications to nonlinear BGK-type models.
\begin{remark}\label{rem:comparison-solutions}
Let $\tau>0$, $\HH$ be a complex Hilbert space and
$\opJ:\DD(\opJ)\subset\HH\to\HH$ be a skew-adjoint operator and $(\opU(t))_{t\in \RR}$ the unitary group generated by it.
For $j=1,2$, let $\opR_j(t)$, $0\le t\le \tau$, be accretive self-adjoint
operators with domain
$\DD(\opR_1(t))=\DD(\opR_2(t))=\DD$ independent of $0 \le t \le \tau$.
Then \[
\ip{x}{\opR_j(t) x} = \norm{\sqrt{\opR_j(t)}x}^2
\]
for all $x \in \DD$ where $\sqrt{\opR_j(t)}$ is the self-adjoint square root of $\opR_j(t)$ given by functional calculus.

More importantly, given $x_j \in C([0, \tau]; \HH)$, $x_j(t) \in \DD$ for $0 \le t \le \tau$ which satisfy \eqref{eq:strongly measurable} and
\begin{equation*}
 x_j(t)=\opU(t)x_0
   -\int_0^t\opU(t-s)\opR_j(s)x_j(s)\dd s,
 \qquad j=1,2,
\end{equation*}
then \eqref{eq:comparison-energy} and \eqref{eq:comparison-mixed-energy} hold.
Indeed,
\[
 \opU(t)^*x_j(t)
 =x_0-\int_0^t\opU(s)^*\opR_j(s)x_j(s)\dd s
\]
is absolutely continuous and
$\frac{\mathrm{d}}{\mathrm{d}t}\bigl( \opU(t)^* x_j(t)\bigr) = -\opU(t)^*\opR_j(t)x_j(t)$.
Hence
\eqref{eq:comparison-energy} follows from the calculation
\begin{align*}
    \frac{\mathrm{d}}{\mathrm{d}t} \norm{x_j(t)}^2 = \frac{\mathrm{d}}{\mathrm{d}t} \norm{\opU(t)^*x_j(t)}^2 = - 2 \underbrace{ \langle \opU(t)^* x_j(t), \opU(t)^* \opR_j(t) x_j(t)\rangle}_{ \norm{\sqrt{\opR_j(t)}x_j(t)}^2}.
\end{align*} 
More generally,
\begin{align*}
 \frac{\mathrm d}{\mathrm{d}t}\Rea\ip{x_1(t)}{x_2(t)}
 &= \frac{\mathrm{d}}{\mathrm{d}t} \Rea\langle \opU(t)^* x_1(t), \opU(t)^* x_2(t)\rangle \\
 &=-\Rea\ip{\opR_1(t)x_1(t)}{x_2(t)}
   -\Rea\ip{x_1(t)}{\opR_2(t)x_2(t)}\\
 &=-\Rea\ip{x_1(t)}{(\opR_1(t)+\opR_2(t))x_2(t)},
\end{align*}
which yields \eqref{eq:comparison-mixed-energy}.
\end{remark}

\subsection{Modal decompositions}\label{sec:modal}

We now proceed with a result that allows us to reduce the computation of the short-time decay of a system to that of a simpler one using modal decompositions which arise, for example, when using Fourier series to decompose the derivatives in the transport operator $v\cdot \nabla_\zeta$ in the $\zeta$-variable.
\begin{assumptions}\label{ass:modal}
Suppose that $\opJ_1, \opR$ are (unbounded) operators on a Hilbert space $\HH$. We assume that the following assertions hold.
    \begin{itemize}
        \item[\textup{(A1)}] The operator $\opJ_1$ is
        closed and skew-symmetric;
        \item[\textup{(A2)}] The operator $\opR$ is
        closed, symmetric and accretive;
        \item[\textup{(A3)}] The intersection
        $\DD(\opJ_1)\cap\DD(\opR)$ is dense in $\HH$. For every
        $\omega\in\RR\setminus\{0\}$, the operator
        $\omega\opJ_1-\opR$ is maximally dissipative with
        \[\DD(\omega\opJ_1-\opR)=\DD(\opJ_1)\cap\DD(\opR).\]
    \end{itemize}
\end{assumptions}
Note that if  $\opR$ is bounded and $\opJ_1$ skew-adjoint, then $\omega\opJ_1-\opR$ with domain $\DD(\omega\opJ_1-\opR)=\DD(\opJ_1)$ is maximally dissipative. Hence \textup{(A3)} automatically follows from \textup{(A1)} and \textup{(A2)} in this case.
Let $I$ be nonempty and countable and let $(\omega_i)_{i\in I}$ be a countable family of real numbers satisfying $|\omega_i|\ge1$ for $i\in I$ and
$|\omega_{i_0}|=1$ for some $i_0\in I$. On
$\HH_I=\bigoplus_{i\in I}\HH$, we define $-\opC_I=\bigoplus_{i\in I}(\omega_i\opJ_1-\opR)$
with domain
\begin{equation*}
     \DD(-\opC_I)=\biggl\{(x_i)_{i \in I}\in\HH_I:
 x_i\in\DD(\opJ_1)\cap\DD(\opR),\sum_{i\in I}
       \norm{(\omega_i\opJ_1-\opR)x_i}^2<\infty\biggr\}.
\end{equation*}
By the Lumer-Phillips theorem, $-\opC_I$ generates a contraction semigroup which we will denote by $(\opT_I(t))_{t\ge0}$.

Our next theorem generalizes the results in \cite{achleitner2025hypocoercivity, roschkowski2025long, achleitner2025modal} to unbounded $\opJ_1$ or $\opR$. Moreover, we can produce the stronger bounds \textup{(M2)} and \textup{(M3)} stated below whereas prior results only obtain \textup{(M1)} in the short-time limit. Moreover, we also obtain a new transfer of the long-time decay. Loosely speaking, the semigroup generated by $-\opC_I$ has the same short-time and approximately the same long-time decay as the semigroup generated by $\opJ_1 - \opR$. It is also interesting to note that the statement \eqref{eq:coercive in the limit} below means that $\opR - \omega \opJ_1$ becomes `coercive in the limit $|\omega| \to \infty$' if $\opR - \opJ_1$ is hypocoercive, a similar phenomenon was already observed in \cite{ArnoldSignorello2022, achleitner2018bgk}.

\begin{theorem}\label{thm:modal}
Suppose that $I$ is nonempty and countable, $(\omega_i)_{i \in I}$ with $|\omega_i| \ge 1$ for $i \in I$ and assume that
$|\omega_{i_0}|=1$ for some $i_0 \in I$.
Furthermore, let $\opJ_1$ and $\opR$ satisfy Assumptions~\ref{ass:modal}. For $\omega\in\RR\setminus\{0\}$, let $(\opT_\omega(t))_{t \ge 0}$ be the
semigroup generated by $\omega\opJ_1-\opR$. Then the following assertions hold.
\begin{itemize}
    \item[\textup{(a)}] Suppose that, for some $c>0$, $a\ge1$ and a function $\eta:[0,\infty)\to[0,\infty)$ with
$\eta(0) = 0$ and $\eta(t)=\smallO(1)$ as $t\to0_+$,
\begin{equation}\label{eq:baseexpansion}
 \norm{\opT_1(t)}^2\le1-ct^a+\eta(t)t^a,
\end{equation}
for all $t\ge0$. Define
\begin{equation}\label{eq:frequencyremainder}
 \widehat\eta(t)=\sup_{t\le r\le2t}\eta(r)+c^2t^a.
\end{equation}
Then for every $t\ge0$, one has
\begin{equation}\label{eq:uniformspeed}
 \sup_{|\omega|\ge1}\norm{\opT_\omega(t)}^2
 \le1-ct^a+\widehat\eta(t)t^a.
\end{equation}
Here $\widehat\eta(t) = \smallO(1)$ and if $\eta(t)=\bigO(t)$, then
$\widehat\eta(t)=\bigO(t)$. In particular, there is $\tau > 0$ such that $\hat{\eta}(t)$ is finite for $0 \le t \le \tau$.

\item[\textup{(b)}]
For every $a\ge1$, the following implications hold as $t\to0_+$.
\begin{enumerate}
\item[\textup {(M1)}] If $\norm{\opT_1(t)}^2=1-\Theta(t^a)$, then
$\norm{\opT_I(t)}^2=1-\Theta(t^a)$;
\item[\textup {(M2)}] If $\norm{\opT_1(t)}^2=1-c t^a+\smallO(t^a)$ with $c>0$, then $\norm{\opT_I(t)}^2=1-c t^a+\smallO(t^a)$;
\item[\textup {(M3)}] If $\norm{\opT_1(t)}^2=1-c t^a+\bigO(t^{a+1})$ with $c>0$, then
$\norm{\opT_I(t)}^2=1-c t^a+\bigO(t^{a+1}).$
\end{enumerate}

\item[\textup{(c)}] Suppose that there are $C, \kappa > 0$ such that $\norm{\opT_1(t)} \le C \mathrm{e}^{-\kappa t}$ for $t\ge 0$. Then for all $\omega \in \RR\setminus(-1, 1)$, it holds that
\begin{equation}\label{eq:comparison long modal}
        \norm{\opT_\omega(t)} \le \tilde C_{|\omega|} \mathrm{e}^{-\frac{\kappa}{2} \ell(C) t}
    \end{equation}
    with $\ell(C)$  and $\tilde C_{A}$ given by \eqref{def:ell_C_C_A}. Hence 
    \begin{equation}\label{eq:comparison long modal all modes}
        \norm{\opT_I(t)} \le \tilde C_1 \mathrm{e}^{-\frac{\kappa}{2} \ell(C) t}
    \end{equation}
    and
    \begin{equation}\label{eq:coercive in the limit}
        \limsup\limits_{|\omega| \to \infty} \norm{\opT_\omega(t)} \le \mathrm{e}^{-\frac{\kappa}{2} \ell(C) t}.
    \end{equation}
\end{itemize}
\end{theorem}

\begin{proof}
The key idea of this proof is to transfer the claim into a statement about the hypocoercivity Gramian and reduce it to the comparison principle, \cref{prop:damping-comparison}, again by iterations.

\noindent
\emph{Proof of \textup{(a)}:} 
We start by showing \textup{(a)} for $\omega \ge 1$. Let $\opG_{\omega, t}$ be the hypocoercivity Gramian of $(\opT_\omega(t))_{t\ge 0}$,
\begin{equation*}
 \opG_{\omega,t}x_0
 =\int_0^t\opT_\omega(s)^*\opR\opT_\omega(s)x_0\dd s
\end{equation*}
for $x_0\in\DD(\opJ_1) \cap \DD(\opR)$ and $t \ge 0$. By \cref{rem:awkward remark}, the assumptions of \Cref{prop:damping-comparison} are satisfied with $A=\omega$,
$x_1(t) = \opT_1(t)x_0$ and $x_2(t) = \opT_\omega(t/\omega)x_0$ which are the solutions to the differential equations
\begin{equation}\label{eq:two systems with different frequency}
    \begin{split}
    \frac{\mathrm{d}}{\mathrm{d}t} x_1(t) = (\opJ_1 - \opR)x_1(t) , \quad \frac{\mathrm{d}}{\mathrm{d}t} x_2(t) = (\opJ_1 - \omega^{-1}\opR)x_2(t) \\
\end{split}
\end{equation}
with $x_1(0)=x_2(0)=x_0$, respectively.
From this, we obtain
\[
\begin{aligned}
\frac1\omega\ip{x_0}{\opG_{1,t}x_0}
 &= \frac{1}{\omega}\int_0^t \ip{\opT_1(s)x_0}{{\opR} \opT_1(s)x_0} \dd s\\
 &\le \frac{1}{\omega} \int_0^t \ip{\opT_\omega(s/\omega)x_0}{{\opR} \opT_\omega(s/\omega)x_0} \dd s\\
 &= \ip{x_0}{\opG_{\omega,t/\omega}x_0}
\end{aligned}
\]
and thus 
\begin{equation}
 \opG_{\omega,t/\omega}\ge\frac1\omega\opG_{1,t} \label{eq:comparison-applied-modal}
\end{equation}
by density.
Equation~\eqref{eq:comparison-energy} and $\opT_\omega(t + s) = \opT_\omega(t) \opT_\omega(s)$ for $t, s \ge 0$ also yield
\begin{equation}\label{eq:gramiancocycle}
 \opG_{\omega,s+t}
 =\opG_{\omega,s}
  +\opT_\omega(s)^*\opG_{\omega,t}\opT_\omega(s)
\end{equation}
for $s, t\ge 0$.
Set
$s=\frac{\omega t}{\lfloor\omega\rfloor}\in[t,2t)$, then splitting into $\lfloor\omega\rfloor$ intervals of length $s/\omega$ and using \eqref{eq:comparison-applied-modal} and \eqref{eq:gramiancocycle} yields
\begin{equation}\label{eq:gramian sum trick}
\begin{split}
     \opG_{\omega,t}
 &\ge \sum_{j=0}^{\lfloor\omega\rfloor-1}
   \opT_\omega(js/\omega)^*\opG_{\omega,s/\omega}
    \opT_\omega(js/\omega)\ge\frac1\omega\sum_{j=0}^{\lfloor\omega\rfloor-1}
   \opT_\omega(js/\omega)^*\opG_{1,s}\opT_\omega(js/\omega).
\end{split}
\end{equation}
But \eqref{eq:gramian sum trick} implies
\begin{equation*}
\begin{aligned}
 \opG_{\omega,t}
 &\ge\frac{\inf\mathrm{spec}\,(\opG_{1,s})}{\omega}
       \sum_{j=0}^{\lfloor\omega\rfloor-1}
       \opT_\omega(js/\omega)^*\opT_\omega(js/\omega)\\
 &=\frac{\inf\mathrm{spec}\,(\opG_{1,s})}{\omega}
       \sum_{j=0}^{\lfloor\omega\rfloor-1}
       \bigl(\Id-2\opG_{\omega,js/\omega}\bigr)\\
 &\ge\frac{\lfloor\omega\rfloor}{\omega}
       \inf\mathrm{spec}\,(\opG_{1,s})\bigl(\Id-2\opG_{\omega,t}\bigr).
\end{aligned}
\end{equation*}
But then
\begin{equation}\label{eq:equalblocks}
 \opG_{\omega,t}\ge
 \frac{\dfrac{\lfloor\omega\rfloor}{\omega}\inf\mathrm{spec}\, (\opG_{1,s})}
      {1+\dfrac{2\lfloor\omega\rfloor}{\omega}\inf\mathrm{spec}\, (\opG_{1,s})}
 \Id.
\end{equation}

For $t\ge 0$ with $\sup_{t\le r\le2t}\eta(r)\ge c$, $\norm{\opT_\omega(t)} \le 1$ yields
\[
 \norm{\opT_\omega(t)}^2
 \le1-ct^a+\widehat\eta(t)t^a.
\]
For $t \ge 0$ with $\sup_{t\le r\le2t}\eta(r)<c$, we have $2\inf\mathrm{spec}\, (\opG_{1,s})\ge(c-\eta(s))s^a$.
Hence
\eqref{eq:equalblocks} yields
\begin{align*}
 \norm{\opT_\omega(t)}^2
 &=1-2\inf\mathrm{spec}\, (\opG_{\omega,t})\\
 &\le\left(1+2\frac{\lfloor\omega\rfloor}{\omega}
                           \inf\mathrm{spec}\, (\opG_{1,s})\right)^{-1}\\
 &\le\left(1+\frac{\lfloor\omega\rfloor}{\omega}
                           (c-\eta(s))s^a\right)^{-1}\\
 &\le\left(1+\left(c-\sup_{t\le s\le2t}\eta(s)\right)t^a\right)^{-1}\\
 &\le1-ct^a+
       \left(\sup_{t\le s\le2t}\eta(s)+c^2t^a\right)t^a.
\end{align*}
where we used
$
 \frac{\lfloor\omega\rfloor}{\omega}s^a
 =\left(\frac{\omega}{\lfloor\omega\rfloor}\right)^{a-1}t^a
 \ge t^a,$
and the last step follows from $\hat c:=c-\sup_{t\le r\le2t}\eta(r)$ and the identity
\begin{align*}
 \left(1+\hat ct^a\right)^{-1}=1-\hat ct^a+\frac{\hat c^2t^{2a}}
       {1+\hat ct^a}.
\end{align*}
Clearly, $\widehat\eta(t)=\smallO(1)$ and if $\eta(t)=\bigO(t)$, then
$\widehat\eta(t)=\bigO(t)$.
Moreover, for $\omega\ge1$,
\begin{equation}\label{eq:modal-adjoint}
 \opT_{-\omega}(t)=\opT_\omega(t)^*,
 \qquad \norm{\opT_{-\omega}(t)}=\norm{\opT_\omega(t)}.
\end{equation}
Indeed, this follows since given $x \in \DD(\opJ_1) \cap \DD(\opR)$,
\[
\frac{\mathrm{d}}{\mathrm{d}s} \ip{\opT_{-\omega}(t-s)x}{ \opT_\omega(s)x} = 0
\]
and thus $\ip{\opT_{-\omega}(t)x}{x} = \ip{x}{\opT_\omega(t)x}$ which concludes the proof of \textup{(a)}.

\noindent
\emph{Proof of \textup{(b)}:} We will deduce \textup{(b)} from \textup{(a)}.
    Since $\opT_{-1}(t) = \opT_1(t)^*$ and using that there is $i_0 \in I$ with $|\omega_{i_0}| = 1$, it holds that 
    \begin{equation}
            \|\opT_1(t)\| \le \sup\limits_{i \in I} \|\opT_{\omega_i}(t)\| = \|\opT_I(t)\|.\label{eq:lower trivial}
    \end{equation}
    To see that \textup{(M2)} holds, assume that $\norm{\opT_1(t)}^2=1-c t^a+\smallO(t^a)$. Hence 
    \eqref{eq:lower trivial} yields the bound $\norm{\opT_I(t)}^2 \ge 1-c t^a+\smallO(t^a)$. Moreover, item \textup{(a)} directly gives $\norm{\opT_I(t)}^2 \le 1-c t^a+\smallO(t^a)$ and thus
    \[
    \norm{\opT_I(t)}^2 = 1-c t^a+\smallO(t^a), \quad t \to 0_+.
    \]
    The proof of \textup{(M3)}
    is the same as that of \textup{(M2)}, since \textup{(a)} asserts that $\hat \eta (t) = \bigO(t)$ if $\eta(t) = \bigO(t)$ as $t \to 0_+$. Item \textup{(M1)} follows since by assumption
    \begin{equation}\label{eq:theta expanded}
        \exists \tau, c_1, c_2 > 0:\, 1 - c_1t^a \le \|\opT_1(t)\|^2 \le 1 - c_2 t^a, \quad 0 \le t \le \tau.
    \end{equation}
    In particular, \eqref{eq:lower trivial} yields $1 - c_1t^a \le \|\opT_I(t)\|^2$ and \textup{(a)} implies $\|\opT_I(t)\|^2 \le 1 - c_2t^a + \smallO(t^a)$ as $t \to 0_+$. The two bounds combined yield \[
    1 - c_1t^a \le \|\opT_I(t)\|^2 \le 1 - \tilde c_2 t^a, \quad 0 \le t \le \tilde\tau,
    \]
    for suitable $0 < \tilde c_2 \le c_2$ and $0 < \tilde \tau \le \tau$ which implies the claim.
    
    \noindent
    \emph{Proof of \textup{(c)}:} Using \textup{(a)} of \cref{cor: decay comparison} applied to the generators of the systems in \eqref{eq:two systems with different frequency}, we get
    \begin{equation}\label{eq:comparison trick long modal}
        \norm{\opT_\omega(t/|\omega|)} \le \tilde C_{|\omega|} \mathrm{e}^{-\frac{\kappa}{2|\omega|} \ell(C) t}
    \end{equation}
    for $t\ge0$ where we used that $\norm{\opT_{-\omega}(t)} = \norm{\opT_{\omega}(t)}$ since $\opT_{-\omega}(t) = \opT_\omega(t)^*$. Plugging $t |\omega|$ into \eqref{eq:comparison trick long modal} for $t$ yields \eqref{eq:comparison long modal} and \eqref{eq:comparison long modal all modes} follows from the trivial bound $\sup\limits_{i \in I} \|\opT_{\omega_i}(t)\| = \|\opT_I(t)\|$ and the fact that $\tilde C_{|\omega|} \le \tilde C_1$ for $|\omega| \ge 1$.
\end{proof}

We will now illustrate the use of \cref{thm:modal} by considering a simple wave equation.
\begin{example}\label{ex:wave}
Let $\sigma>0$ and consider the damped wave equation
\[
 \partial_{t}^2 q(t, \zeta)+\sigma \partial_t q(t, \zeta)- \partial_\zeta^2 q(t, \zeta) =0,\quad q(0,\zeta) = q_0(\zeta), \quad \partial_t q(0,\zeta) = q_1(\zeta)
\]
where $(t, \zeta) \in [0, \infty) \times \TT$ and $q(t,\zeta)$ describes the elongation of the wave at position $\zeta$ and time $t$.
Writing
$x=\begin{pmatrix}q_\zeta\\q_t\end{pmatrix}$ like in \cite{jacob2012linear}
yields the first-order system
\[
 \partial_t x
 =
 \left(
 \begin{pmatrix}0&1\\1&0\end{pmatrix}\partial_\zeta
 -
 \opR
 \right)x,
 \qquad
 \opR=\begin{pmatrix}0&0\\0&\sigma\end{pmatrix}.
\]
On $\HH:=L^2(\TT;\CC^2)$, define
$\opJ x
 :=
 \begin{pmatrix}0&1\\1&0\end{pmatrix}\partial_\zeta x$ with $
 \DD(\opJ)=H^1(\TT;\CC^2)$
and let $\opR$ act by pointwise multiplication, with
$\DD(\opR)=\HH$.
Let $\PiInf \in \BB(\HH)$ denote the projection
onto the closed subspace
 \[\left\{
 \begin{pmatrix}x_1\\x_2\end{pmatrix}\in\HH:
 \int_{\TT}x_1(\zeta)\dd\zeta=0
 \right\}^\perp = \mathrm{span}(e_1) \subset \HH\] and set $I=\mathbb Z\setminus\{0\}$. Using a Fourier expansion in $\zeta$, we get
$x(\zeta)=\sum_{\omega\in \mathbb{Z}}
              e^{\ii\omega\zeta}x_\omega$ for $x \in \HH$
with the coefficients given by $x_\omega = \int_{\TT} \mathrm{e}^{-\ii \omega \zeta} x(\zeta)\dd\zeta$,
\[
 \partial_t x_\omega
 =\bigl(\opJ_\omega-\opR\bigr)x_\omega,
 \qquad
 \opJ_\omega
 :=\omega\begin{pmatrix}0&\ii\\\ii&0\end{pmatrix}
 =\omega\opJ_1,
 \qquad \omega\in \mathbb Z.
\]
Let $\opT_\omega(t):=e^{t(\opJ_\omega-\opR)}$.
By \cite[Theorem~2.7]{achleitner2023short}, it holds that
\[
 \norm{\opT_1(t)}_{\BB(\CC^2)}^2
 =1-\frac{\sigma}{6}t^3+\bigO(t^4),
 \qquad t\to0_+.
\]
Since $|\omega|\ge1$ for every $\omega\in I$ and $1\in I$,
\Cref{thm:modal}\,\textup{(b)} can be applied on $\CC^2$ to the pair
$(\opJ_1,\opR)$ with $I = \mathbb Z \setminus \{0\}$ and $\omega_i = i$ for $i \in I$ which yields
\begin{equation}
 \norm{\opT(t) - \PiInf}^2
 =\max\bigl(
     \norm{\opT_I(t)}^2, \mathrm{e}^{-2\sigma t} \bigr)=1-\frac{\sigma}{6}t^3+\bigO(t^4),
 \quad t\to0_+, \label{eq:wave short}
\end{equation}
where $(\opT(t))_{t\ge0}$ is the contraction semigroup generated
by $\opJ - \opR$ on $\HH$. The results in \cite{roschkowski2025long, achleitner2025modal} yield $\norm{\opT(t) - \PiInf}^2 = 1 - \Theta(t^3)$ as $t \to 0_+$, here we obtained the stronger asymptotic \eqref{eq:wave short}. We refer to \cite{miclo2013etude} for the complete calculation of $\norm{\opT(t) - \PiInf}^2$ for any $t \ge 0$.
\end{example}

We also record a related consequence of \cref{prop:damping-comparison}, namely that it can be used to study the decay rates of the macroscopic limit of a degenerately dissipative system without deriving it beforehand \cite{evans2026class}.
Here we consider the particular case of diffusive scaling. We again observe the constant $1$ before the exponential in the scaled limit which may be informally stated as `system becomes coercive in the limit'.
\begin{corollary}\label{cor:macro}
    Let $\opJ_1$ be a closed skew-symmetric operator and $\opR$ a closed symmetric accretive operator on a Hilbert space $\HH$ such that $\frac{1}{\delta} \opJ_1 - \frac 1 {\delta^2} \opR$
    generates a semigroup $(\opT^{(\delta)}(t))_{t \ge 0}$ for every $\delta > 0$.
    If \[
    \exists C, \kappa > 0\,\, \forall t\ge 0:\, \norm{\opT^{(1)}(t)} \le C \mathrm{e}^{-\kappa t},
    \]
    then with $\ell(C)$ given by \eqref{def:ell_C_C_A}
    , it holds that
    \[
    \forall t\ge 0:\, \limsup\limits_{\delta \to 0_+}\norm{\opT^{(\delta)}(t)} \le  \mathrm{e}^{-\frac{\kappa}{2}\ell(C) t}.
    \]
\end{corollary}
\begin{proof}
    We use \cref{prop:damping-comparison} with $A = \frac{1}{\delta}$ for $0 < \delta < 1$ and the two generators $\opJ_1 - \opR$ and $\opJ_1 - \frac{1}{\delta} \opR$ which generate the semigroups $(\opT^{(1)}(t))_{t\ge0}$ and $(\opT^{(\delta)}(\delta t))_{t\ge0}$, respectively. \cref{cor: decay comparison} yields
    \[
    \norm{\opT^{(\delta)}(\delta t)} \le \tilde C_{\delta^{-1}} \mathrm{e}^{-\frac{\kappa}{2} \ell(C) \delta t}.
    \]
    Plugging in $\delta^{-1}t$ for $t$, we get
    \[
    \norm{\opT^{(\delta)}(t)} \le \tilde C_{\delta^{-1}} \mathrm{e}^{-\frac{\kappa}{2} \ell(C) t}
    \]
    for all $t \ge 0$ and this yields the claim since $\tilde C_{\delta^{-1}} \to 1$ as $\delta \to 0_+$.
    
\end{proof}

\subsection{Hypocoercivity without confinement}\label{sec:no-conf}
We point out that \cref{prop:damping-comparison} can be used to study hypocoercivity without confinement \cite{bouin2020hypocoercivity}. Here we prove a result that is similar to Theorem~1 in \cite{bouin2020hypocoercivity}. We do not use an assumption of the form $\Pi \opJ \Pi = 0$ where $\Pi$ is the projection onto $\ker \opR$. In particular, our result can be applied to kinetic equations with several local conservation laws. However, in \cite{bouin2020hypocoercivity} it is not assumed that $\opR$ is symmetric which allows one to treat non-symmetric scattering operators.

Before stating this result, we need to set up some notation. Suppose that for each $k \in \RR^d$, $\opJ_{k}$ is a closed skew-symmetric operator and that $\opR$ is a closed symmetric accretive operator on $\HH$ such that $\opJ_{k} - \opR$ generates a semigroup $(\opT_{k}(t))_{t\ge0}$ on $\HH$. Furthermore, assume that $k\mapsto \opT_k(t)x$ is strongly measurable for all $t\ge0, x\in \HH$.
By $(\opT_{\RR^d}(t))_{t\ge 0}$, we denote the semigroup on $L^2(\RR^d; \HH)$ defined by
\[
(\opT_{\RR^d}(t) x)(k) = \opT_k(t) x(k)
\]
for $x \in L^2(\RR^d; \HH)$ and almost all $k \in \RR^d$. Note that the strong continuity of $(\opT_{\RR^d}(t) x)$ follows from the dominated convergence theorem in Hilbert spaces, although we will not need this property.

\begin{theorem}\label{thm:no conf}
Let $\opJ_{k}$ be a closed skew-symmetric operator for all $k \in \RR^d$, and let $\opR$ be a closed symmetric accretive operator on the Hilbert space $\HH$ such that $\opJ_{k} - \opR$ is unitarily equivalent to $|k|\opJ_{k/|k|} - \opR$ for $k \in \RR^d \setminus\{0\}$ and generates a semigroup $(\opT_{k}(t))_{t\ge0}$ on $\HH$. Furthermore, assume that $k \mapsto \opT_k(t)x$ is strongly measurable for every $t\ge0, x\in \HH$ and that there are $C, \kappa >0$ such that
    \begin{equation}\label{eq:noconf ass}
        \forall t\ge0:\,\sup\limits_{\substack{k \in \RR^d \\ |k|=1}}\norm{\opT_{k}(t)} \le C \mathrm{e}^{-\kappa t}.
    \end{equation}
    Then there is $K>0$ such that for all $x \in L^2(\RR^d; \HH) \cap L^\infty(\RR^d; \HH)$, it holds that
    \begin{equation}
        \forall t\ge 0:\, \norm{\opT_{\RR^d}(t)x}^2_{L^2(\RR^d; \HH)} \le K \frac{\norm{x}^2_{L^2(\RR^d; \HH)} + \norm{x}^2_{L^\infty(\RR^d; \HH)} }{(1 + t)^{d/2}}
    \end{equation}
\end{theorem}
\begin{proof}
\emph{Step 1 (estimate high frequencies):}
    We will estimate the norms $\norm{\opT_k(t)}$ for every $k \in \RR^d$. 
    Fix $k \in \RR^d$ with $|k|\ge 1$ and use item \textup{(c)} of \cref{thm:modal} to get, given $t \ge 0$ that
    \begin{equation}\label{eq:no conf 1}
        \norm{\opT_{k}(t)} = \norm{(\opT_{ \frac{k}{|k|}})_{|k|}(t)} \le \tilde C_1 \mathrm{e}^{-\frac{\kappa}{2} \ell(C) t}.
    \end{equation}    
    \noindent
    \emph{Step 2 (estimate low frequencies):}
    To estimate the modes with $0 < |k| < 1$, apply \textup{(a)} in \cref{cor: decay comparison} with $A = |k|^{-1}$ to the semigroups $(\opT_{k}(t/|k|))_{t\ge0}$ and $(\opT_{k/|k|}(t))_{t\ge0}$
    with generators $\opJ_{\frac{k}{|k|}} - |k|^{-1} \opR$ and $\opJ_{\frac{k}{|k|}} - \opR$, respectively. This yields
    \begin{equation*}
        \norm{\opT_k(t/|k|)} \le \tilde C_1 \mathrm{e}^{-\frac{ \kappa }{2} |k|\ell(C) t}
    \end{equation*}
    and plugging in $t|k|$ for $t$ yields 
    \begin{equation}\label{eq:no conf 2}
         \norm{\opT_k(t)} \le \tilde C_1 \mathrm{e}^{-\frac{ \kappa }{2} |k|^2\ell(C) t}.
    \end{equation}

    \noindent
    \emph{Step 3 (combine the estimates):} This step is similar to the conclusion of the mode by mode analysis of \cite{bouin2022fractional}. Take $x \in L^2(\RR^d; \HH) \cap L^\infty(\RR^d; \HH)$ and combine \eqref{eq:no conf 1} and \eqref{eq:no conf 2} to get
    \begin{align*}
        \norm{\opT_{\RR^d}(t)x}^2_{L^2(\RR^d;\HH)}
        &= \int_{\RR^d} \norm{\opT_k(t)x(k)}^2 \dd k \\
        &= \int_{|k| \ge 1} \norm{\opT_{k}(t) x(k)}^2 \dd k + \int_{|k| \le 1} \norm{\opT_{k}(t) x(k)}^2 \dd k \\
        &\le \tilde C_1^2 \mathrm{e}^{-\kappa\ell(C) t}\norm{x}^2_{L^2(\RR^d; \HH)} 
        +\tilde{C}_1^2 \biggl( \int_{\RR^d} \mathrm{e}^{-\kappa |k|^{2}\ell(C)t} \dd k \biggr) \norm{x}^2_{L^\infty(\RR^d; \HH)} \\
        &\le K \frac{\norm{x}^2_{L^2(\RR^d; \HH)} + \norm{x}^2_{L^\infty(\RR^d; \HH)} }{(1 + t)^{d/2}}
    \end{align*}
    for a suitable $K > 0$ independent of $t \ge 1$. In the last step, we used that
    \[
    \int_{\RR^d} \mathrm{e}^{- \kappa |k|^{2} \ell(C)t} \dd k = \biggl(\frac{\pi}{\kappa \ell(C) t}\biggr)^{d/2}.
    \]
    The claim now follows by possibly replacing $K$ by a larger $K$ to obtain the claimed bound for $0 \le t \le 1$.
\end{proof}

\begin{corollary}\label{cor:transfer from T to R}
 Suppose that $\MM \in L^1(\RR^d; \RR)$ with $\MM(v) > 0$ only depends on $|v|$ for all $v \in \RR^d$ and consider the operator $\opJ = - v \cdot \nabla_\zeta$ on the Hilbert space $L^2(\RR^d \times \RR^d; \dd \mu)$ or $ L^2(\TT^d \times \RR^d;  \dd \mu)$ with domain 
 \[
 \DD(\opJ) = \{f \in L^2(\RR^d \times \RR^d; \dd \mu)\,|\, \opJ f \in L^2(\RR^d \times \RR^d; \dd \mu)\} 
 \]
 and  \[
 \DD(\opJ) = \{f \in L^2(\TT^d \times \RR^d;  \dd \mu)\,|\, \opJ f \in L^2(\TT^d \times \RR^d;  \dd \mu)\}, 
 \]
 respectively where $\dd \mu = \MM^{-1} \dd \zeta \dd v$. Furthermore, assume that $\opR$ is a closed symmetric and accretive operator on $L^2(\MM^{-1}\dd v)$ and also let $\opR$ denote the operator defined by $(\opR f)(\zeta, v) = (\opR f(\zeta, \cdot))(v)$ such that $\opJ - \opR$ generates a semigroup $(\opT(t))_{t \ge 0}$ on both, $L^2(\RR^d \times \RR^d; \dd \mu)$ and $ L^2(\TT^d \times \RR^d;  \dd \mu)$. Moreover, suppose that $\opR$ is rotationally symmetric, i.e. $(\opR f)(\mathcal V^{-1} v) = (\opR (f \circ \mathcal{V}^{-1}))(v)$ for all orthogonal linear maps $\mathcal V:\RR^d\to \RR^d$, that $k \mapsto \opT_k(t)f_0$ and
    \[
    \exists C, \kappa > 0:\, \forall t\ge 0:\, \norm{\opT(t) - \PiInf}_{L^2(\TT^d \times \RR^d;  \dd \mu)} \le C\mathrm{e}^{-\kappa t}
    \]
    where $\PiInf$ is the projection onto $\ker \opJ \cap \ker \opR$ on $L^2(\TT^d \times \RR^d;  \dd \mu)$.
    Then
    \begin{equation}\label{eq:transfer T to R}
        \begin{split}
        &\exists K > 0:\, \forall f_0 \in L^2(\RR^d \times \RR^d; \dd \mu)\cap L^2(\MM^{-1}\dd v; L^1(\RR^d)), t\ge 0:\\
    &\qquad \norm{\opT(t)f_0}_{L^2(\RR^d \times \RR^d; \dd \mu)}^2 \le K  \frac{\|f_0\|^2_{L^2(\RR^d \times \RR^d; \dd \mu)} + \norm{f_0}^2_{L^2(\MM^{-1}\dd v; L^1(\RR^d))}}{(1 + t)^{d/2}}.
    \end{split}
    \end{equation}
\end{corollary}
\begin{proof}
    Since $\opR$ only acts on the $v$-variable, we can use Fourier series to decompose
    to the equation
    \[
    \partial_t f = (\opJ - \opR)f
    \]
    to obtain
    \[
    \partial_t f_k = (-\ii k \cdot v - \opR)f_k
    \]
    for $k \in \mathbb{Z}^d$. With $(\opT_k(t))_{t \ge 0}$ denoting the semigroup generated by $(-\ii k \cdot v - \opR)$, we directly obtain
    \[
    \exists C, \kappa > 0\,\, \forall k=\{\xi \in \RR^d\,:\, |\xi|=1\}, t\ge 0:\, \norm{\opT_{e_1}(t)}_{L^2(\RR^d; \MM^{-1}\dd v)} \le C\mathrm{e}^{-\kappa t}
    \]
    and hence, by rotational symmetry of $\opR$ and $\MM$, also
    \begin{equation}\label{eq:step 1 transfer T to R}
        \exists C, \kappa > 0:\, \forall k \in \RR^d, |k|=1, t\ge 0:\, \norm{\opT_{k}(t)}_{L^2(\RR^d; \MM^{-1}\dd v)} \le C\mathrm{e}^{-\kappa t}.
    \end{equation}
    By Plancherel's theorem, with $f_0 \in L^2(\RR^d \times \RR^d; \dd \mu)\cap L^2(\MM^{-1}\dd v; L^1(\RR^d))$
    \begin{equation}\label{eq:step 2 transfer T to R}
        \norm{\opT(t) f_0}_{L^2(\RR^d \times \RR^d; \dd \mu)}^2 = (2\pi)^{-d} \int_{\RR^d} \norm{\opT_k(t) \hat{f}_0(k, \cdot)}^2_{L^2(\RR^d; \MM^{-1}\dd v)} \dd k
    \end{equation}
    where $\hat{f}_0(k, v) = \int_{\RR^d} f_0(\zeta, v) \mathrm{e}^{-i k \cdot \zeta} \dd \zeta$ and \begin{equation}\label{eq:step 3 transfer T to R}
        \norm{\hat{f}_0}_{L^\infty(\RR^d; L^2(\RR^d; \MM^{-1}\dd v))} \le \norm{f_0}_{L^2(\MM^{-1}\dd v; L^1(\RR^d))}.
    \end{equation}
    Combining \eqref{eq:step 1 transfer T to R} -- \eqref{eq:step 3 transfer T to R} and using \cref{thm:no conf}, we obtain the claimed estimate \eqref{eq:transfer T to R}.
\end{proof}

In the next section we will apply our results to BGK-type models.

\section{Application to BGK-type equations}
\label{sec:bgk models}

We start by introducing the notations necessary to analyze the BGK-type models considered in this work. These represent a particularly interesting class to apply our method.
For the application to kinetic equations, we define
\begin{equation}\label{eq:hilbert bgk}
 \begin{gathered}
 \MM(v):=(2\pi)^{-d/2}e^{-|v|^2/2},\,
 \mathrm d\mu:=\MM(v)^{-1}\mathrm d\zeta\,\mathrm dv,\,
 \HH:=L^2(\TT^d\times\RR^d,\mathrm d\mu),
 \end{gathered}
\end{equation}
with the inner product $\ip{f}{g}=\int\overline f g\,\mathrm d\mu$ on $\HH$.
For $f\in\HH$, let
$\rho_f(\zeta):=\int_{\RR^d}f(\zeta,v)\dd v$.
The local and global equilibrium projections are
\begin{equation}\label{eq:def projections}
 \begin{aligned}
 (\mathsf\Pi f)(\zeta,v):=\rho_f(\zeta)\MM(v),\quad 
 (\PiInf f)(\zeta,v):=\MM(v)\int_{\TT^d}\rho_f(\zeta')\dd\zeta',
 \end{aligned}
\end{equation}
respectively.
We assume that $\nu: \mathbb R^d \to [1, \infty)$ is a measurable function with 
\begin{equation}\label{eq:ass nu}
    \begin{split}
        &\exists \tilde \nu : [0, \infty) \to [1, \infty):\, \, \forall v\in \RR^d:\, \nu(v) = \tilde \nu(|v|), \\
        &\exists C, \beta > 0:\,\forall v\in \RR^d:\, \nu(v) \le C\bigl(1 +  |v|^\beta\bigr).
    \end{split}
\end{equation}
The operator $\opK$ is defined by
\begin{equation}\label{eq:scattering intro}
    (\opK f)(\zeta,v)
    =\frac{\nu(v)\MM(v)}
           {\int_{\RR^d}\nu(w)\MM(w)\,\mathrm{d}w}
      \int_{\RR^d}\nu(w)f(\zeta,w)\,\mathrm{d}w,
\end{equation}

\subsection{Linear BGK-type equations}\label{sec:lorentz}

We start by considering linear equations. This expands the discussions of \cite{achleitner2025hypocoercivity} to the BGK-type equation with Maxwellian equilibrium and velocity-dependent $\nu$.
Consider the linear BGK-type equation with spatially varying relaxation rate $\sigma$ defined by
\begin{equation}\label{eq:bgklinear}
 \partial_t f+v\cdot\nabla_\zeta f
 =\sigma(\zeta)\bigl(\opK f-\nu f\bigr),
 \qquad f(t=0)=f_0,
\end{equation}
where $f=f(t,\zeta,v)$ for $(t,\zeta,v)\in[0,\infty)\times\TT^d\times\RR^d$
and $\sigma: \TT^d \to [0, \infty)$ is assumed to be measurable.
On the Hilbert space $\HH$ defined in \eqref{eq:hilbert bgk}, the unitary transport group $f(\zeta,v)\mapsto f(\zeta-vt,v)$ has the generator
\begin{equation}\label{eq:free transport}
 \opJ=- v\cdot\nabla_\zeta,\
 \DD(\opJ)=\{f\in \HH\, |\, v \cdot \nabla_\zeta f \in \HH \text{ distributionally}\}.
\end{equation}
We will also write $\nu$ for the operator of multiplication by $\nu$ on the Hilbert spaces $\HH$ and $L^2(\MM^{-1}\dd v)$ and $\sigma$ for the multiplication operator by $\sigma$ on $\HH$.
Hence $\sigma$ commutes with $\nu$ and $\opK$ on $\HH$.
Here $\opK$ defines a bounded, self-adjoint operator with norm
$\norm{\opK}
 =\frac{\int_{\RR^d}\nu(v)^2\MM(v)\dd v}
        {\int_{\RR^d}\nu(v)\MM(v)\dd v}<\infty.$
For $f \in \DD(\nu)$, we have
\begin{align}
 \ip{f}{(\nu-\opK)f}
 &=\int_{\TT^d} \biggl(\int_{\RR^d}|f(\zeta, v)|^2 \nu(v)\MM^{-1}(v)\dd v
   -\frac{\left|\int_{\RR^d} f(\zeta, v)\nu(v)\dd v\right|^2}
    {\int_{\RR^d}\nu(v)\MM(v)\dd v} \biggr) \dd \zeta \nonumber\\
& =\int_{\TT^d}\inf_{z\in\CC}\int_{\RR^d}|f(\zeta, v) \MM^{-1}(v)-z|^2\nu(v)\MM(v)\dd v \dd\zeta \nonumber\\
& \ge\int_{\TT^d}\inf_{z\in\CC}\int_{\RR^d}|f(\zeta, v) \MM^{-1}(v)-z|^2\MM(v)\dd v \dd\zeta \label{eq:collision-gap} \\
&= \int_{\TT^d} \biggl(
\int_{\RR^d} |f(\zeta, v)|^2 \MM^{-1}(v)\dd v - \biggl| \int_{\RR^d} f(\zeta, v)\dd v \biggr|^2
\biggr)\dd\zeta \nonumber\\
&= \norm{(1-\mathsf \Pi) f}^2.\nonumber
\end{align}
Consequently, if $0 < \sigma_- \le \sigma(\zeta) \le \sigma_+ < \infty$ for $\sigma_-, \sigma_+ > 0$ and $\zeta \in \TT^d$, $\opR := \sigma (\nu - \opK)$ is a self-adjoint and accretive operator with domain $\DD(\nu)$.
Moreover, it holds that $(\nu-\opK)\MM=0$ and $\int_{\RR^d}(\nu-\opK)f\dd v=0$.
Both $\ker\PiInf$ and $(\ker \PiInf)^\perp$ are therefore invariant under $\opJ$ and $\opR$.

For constant $\sigma>0$, Fourier expansion of $\opJ$ in $\zeta$ yields
\begin{equation}\label{eq:modal bgk}
 \begin{split}
     &(\opJ_kf_k)(v)=-\ii(k\cdot v)f_k(v),\\
     &\DD(\opJ_k)
     =\left\{f\in L^2(\MM^{-1}\dd v):
        \int_{\RR^d}|k\cdot v|^2|f(v)|^2\MM(v)^{-1}\dd v<\infty\right\},
 \end{split}
\end{equation}
with $f(\zeta,v)=\sum_{k\in\mathbb Z^d}e^{\ii k\cdot\zeta}f_k(v)$ where $f_k(v) = \int_{\TT^d} \mathrm{e}^{-\ii k\cdot \zeta} f(\zeta, v)\dd\zeta$.
We will also use the symbols $\mathsf\Pi$ and $\opK$ for the operators
\begin{equation}\label{eq:def proj on M}
 \begin{split}
     (\mathsf\Pi f)(v)&=\MM(v)\int_{\RR^d}f(w)\dd w,\\ (\opK f)(v)
    & =\frac{\nu(v)\MM(v)}
           {\int_{\RR^d}\nu(w)\MM(w)\,\mathrm{d}w}
      \int_{\RR^d}\nu(w)f(w)\,\mathrm{d}w
 \end{split}
\end{equation}
for $f\in L^2(\MM^{-1}\dd v)$.
For every $\omega\ne0$, it holds that
\[
 \norm{(-\ii\omega v_1-\sigma\nu)f}^2
 =\omega^2\norm{v_1f}^2+\sigma^2\norm{\nu f}^2.
\]
In particular,
Assumptions~\ref{ass:modal} hold with $\opJ_{e_1}$ in place of $\opJ_1$ and $\opR := \sigma (\nu - \opK)$ defined on $L^2(\MM^{-1} \dd v)$ with domain $\DD(\opR) = \DD(\nu)$.
Rotational invariance of both $\MM$ and $\nu$ in \eqref{eq:ass nu} yields that
$\opJ_k-\opR$ and $|k|\opJ_{e_1}-\opR$ are unitarily
equivalent for $k\ne0$ where $e_1\in \RR^d$ denotes the first canonical unit vector.
Finally, we define \begin{equation} \label{eq:c_nu}
    c_\nu := \frac{1}{6} \int_{\RR^d} |v_1|^2 \nu(v) \MM(v) \dd v.
\end{equation}

\begin{lemma}\label{lem:lorentzgramian}
Let $d\in\NN$, $\nu:\RR^d\to[1,\infty)$ be measurable and satisfy \eqref{eq:ass nu} and let $\opK, \mathsf\Pi$ be defined as in \eqref{eq:def proj on M} and $\MM$ as in \eqref{eq:hilbert bgk}. Consider $\opJ_{k}=-\ii k\cdot v$ for $k \in \mathbb{Z}^d$ as in
\eqref{eq:modal bgk}, $\opR=\sigma(\nu-\opK)$ for $\sigma>0$. Let $\opG_{k, t}$ denote the hypocoercivity Gramian of the system $\dot f=(\opJ_{k}-\opR)f$ on $L^2(\RR^d; \MM^{-1}\dd v)$. Then there is $K>0$, depending
only on $\sigma,d$ and $\nu$, such that with $c_\nu$ defined as in \eqref{eq:c_nu}, it holds that
\begin{equation}\label{eq:base-gramian-bound}
 \left|\inf\mathrm{spec}(\opG_{e_1, t})
 -\sigma\frac{c_\nu}{2} t^3\right|
 \le Kt^4
\end{equation}
for $t\ge 0$ and 
\begin{equation}\label{eq:plug in M}
    \biggl| \norm{\sqrt{\opG_{k, t}}\opU_k(-t/2) \MM}^2 - \sigma \frac{c_\nu}{2} |k|^2 t^3  \biggr| \le  K |k|^3 t^4
\end{equation}
where $(\opU_{k}(t))_{t\in\RR}$ is the unitary group generated by
$\opJ_{k}$ on $L^2(\MM^{-1}\dd v)$.
\end{lemma}
\begin{proof}
Given any $h \in \DD(\opJ_{e_1}) \cap \DD(\opR)$, the hypocoercivity Gramian reads
\[
\opG_{e_1, t} h = \int_0^t \opT_{e_1}(s)^* \opR \opT_{e_1}(s) h \, \mathrm{d}s
\]
as a Bochner integral on $L^2(\MM^{-1}\dd v)$.
We use a similar argument as in \cite[Subsection~2.2]{trelat2026two}, also see \cite{trelat2026optimal} which replaces the constructions used in
\cite[Lemma~A.4]{achleitner2023short} and
\cite[Lemma~4.9]{achleitner2025hypocoercivity}. Instead of estimating $\ip{h}{\opG_{e_1, t}h}$, we estimate the centered quantity $\ip{\opU_{e_1}(t/2)^*h}{\opG_{e_1, t}\opU_{e_1}(t/2)^*h}$. This approach takes advantage of the favorable property 
\[
\inf\mathrm{spec}\,(  \opG_{e_1, t}) = \ip{\opU_{e_1}(-t/2)\MM}{\opG_{e_1, t}\,\opU_{e_1}(-t/2)\MM} + \bigO(t^4)
\] 
which is helpful since $\MM$ does not depend on $t$.

Although $\opJ_{|k|e_1}= |k|\opJ_{e_1}$ and $\opR$ are unbounded, products of these
operators applied to $\MM$ are finite sums of vectors
$v_1^m\nu^n\MM$, $m,n\in\mathbb N_0$.
All such vectors belong to $\DD(\opJ_{e_1})\cap\DD(\opR)$,
since $\nu$ satisfies \eqref{eq:ass nu}.
Consequently, given $0 \le s\le t$ and $|k| \ge 1$, it holds that
\begin{align}
    \opU_{|k|e_1}(\pm t/2) \MM &= \MM  \pm |k|\opJ_{e_1} \MM \frac{t}{2} + \bigO(|k|^2t^2), \label{eq:expand U on M}\\
    \opT_{\pm |k|e_1}(s)\MM&=\MM\pm |k|\opJ_{ e_1}\MM s+\bigO(|k|^2s^2), \label{eq:expand T on M}\\
    \opT_{|k|e_1}(s)\opJ_{e_1}\MM
    &=\opJ_{e_1}\MM+\bigO(|k|s),  \notag
\end{align}
thus
\begin{equation}\label{eq:base-centered-taylor}
\begin{aligned}
 \opT_{|k|e_1}(s)\opU_{|k|e_1}(t/2)^*\MM
 &=\MM+|k|(s-t/2)\opJ_{e_1}\MM+\bigO(|k|^2t^2)
\end{aligned}
\end{equation}
where all remainders are understood with respect to the graph norm $\|\cdot \| + \|\opR \cdot\|$ of $\opR$.
To see that \eqref{eq:plug in M} holds, compute, using \eqref{eq:base-centered-taylor},
\begin{equation}\label{eq:comp lower}
\begin{aligned}
 \alpha_{|k|, t}
 &:=\ip{\MM}{\opU_{|k|e_1}(t/2)\opG_{|k|e_1, t}\,
                          \opU_{|k|e_1}(t/2)^*\MM}\\
 &=\int_0^t\norm{\sqrt{\opR}\opT_{|k|e_1}(s)
                              \opU_{|k|e_1}(t/2)^*\MM}^2\dd s \\       
 &= \norm{\sqrt{\opR}\opJ_{e_1}\MM}^2 \, |k|^2\int_0^t (s - \frac{t}{2})^2\dd s + \bigO(|k|^3t^4)\\ 
 &=\sigma\frac{c_\nu}{2} |k|^2t^3
       +\bigO(|k|^3t^4),
\end{aligned}
\end{equation}
for $|k|t \le 1$
where we used $\opR\MM=0$, $\opK(v_1\MM)=0$ and $\bigO(|k|^3t^4) + \bigO(|k|^4t^5) = \bigO(|k|^3 t^4)$ for $|k|t \le 1$.
Moreover, \eqref{eq:comp lower} also holds for $|k|t \ge 1$ since $\alpha_{|k|, t} \le Ct$ for some $C>0$ which implies
\[
\bigl|\alpha_{|k|, t} - \sigma \frac{c_\nu}{2}|k|^2 t^3 \bigr| \le C t + \sigma \frac{c_\nu}{2}|k|^2 t^3 \le \bigl(  C + \sigma \frac{c_\nu}{2}  \bigr) |k|^3 t^4
\]
for $|k|t \ge 1$.
But \eqref{eq:comp lower} implies \eqref{eq:plug in M} since $\opG_{|k|e_1, t}$ and $\opG_{k, t}$ are unitarily equivalent for $k \in \mathbb{Z}^d$.

We proceed to prove \eqref{eq:base-gramian-bound}. Assume that $h \in L^2(\MM^{-1} \dd v)$ with $\norm{h}=1$. There is $0 \le |a| \le 1$ with $h=a\MM+h_\perp$,
$h_\perp\perp\MM$ and $|a|^2=1-\norm{h_\perp}^2$. By
\eqref{eq:base-centered-taylor},
\begin{align*}
 \opG_{e_1, t}\opU_{e_1}(t/2)^*\MM
 &=\int_0^t(s-t/2)\opR\opJ_{e_1}\MM\dd s+\bigO(t^3)
 =\bigO(t^3).
\end{align*}
Since $\int_0^t (s - t/2) \dd s = 0$, there is $C>0$, depending only on $\sigma,d,\nu$, such that
\begin{equation}\label{eq:base-centered-cross}
 \norm{\opU_{e_1}(t/2)\opG_{e_1, t}
                  \opU_{e_1}(t/2)^*\MM}\le Ct^3
\end{equation}
for $0\le t\le1$.
By \eqref{eq:expand U on M}, we have $\langle \MM, \opU_{e_1}(t/2)^* h_\perp \rangle = \bigO(t)$ as $t \to 0_+$ and thus \eqref{eq:collision-gap} implies that there is $0 < \tau \le 1$ such that
\begin{align}
 &
 \ip{h_\perp}{\opU_{e_1}(t/2)\opG_{e_1, t}
                         \opU_{e_1}(t/2)^*h_\perp}\ge \frac{\sigma}{2} t\norm{h_\perp}^2
                         \label{eq:coercive on orth comp}
\end{align}
for $0 \le t \le \tau$.
 Combining \eqref{eq:base-centered-cross} and \eqref{eq:coercive on orth comp}, we get
\begin{equation}
 \begin{split}
     \ip{h}{\opU_{e_1}(t/2)\opG_{e_1, t}
                          \opU_{e_1}(t/2)^*h}
 &=|a|^2\alpha_{1, t}
   +2\Rea\left(\overline a\ip{\MM}{\opU_{e_1}(t/2)
                 \opG_{e_1, t}\opU_{e_1}(t/2)^*h_\perp}\right)\\
 &\quad+\ip{h_\perp}{\opU_{e_1}(t/2)\opG_{e_1, t}
                                \opU_{e_1}(t/2)^*h_\perp}\\
 &\ge\alpha_{1, t}+
       \left(\frac{\sigma t}{2}-\alpha_{1, t}\right)\norm{h_\perp}^2
          -2Ct^3\norm{h_\perp}\\
 &\ge\alpha_{1, t}+\frac{\sigma}{4}t\norm{h_\perp}^2
          -2Ct^3\norm{h_\perp}\\
 &\ge\alpha_{1, t}-\frac{4C^2}{\sigma}t^5
 \end{split} \label{eq:comp upper}
\end{equation}
for $0 \le t \le \tau$ where we applied
Young's inequality in the last step after decreasing $\tau$ if necessary. By \eqref{eq:comp upper}, we obtain
\[
 \alpha_{1, t} - \bigO(t^4)
 \le\inf\mathrm{spec}(\opG_{e_1, t})\le\alpha_{1, t} + \bigO(t^4),
 \qquad t \to 0_+.
\]
This proves \eqref{eq:base-gramian-bound}, since $0\le\opG_{e_1, t}\le\frac12\Id$ which follows by \eqref{eq:comparison-energy}.

\end{proof}
Our general results about modal decompositions in \cref{thm:modal} now directly apply to the BGK-type equation \eqref{eq:bgklinear} for constant relaxation rates $\sigma>0$.
\begin{proposition}\label{thm:lorentzconstant}
Suppose that $\HH$ is defined as in \eqref{eq:hilbert bgk},
$\mathsf\Pi$ and $\PiInf$ are as in \eqref{eq:def projections},
$\opJ$ is defined in \eqref{eq:free transport} and
$\opR=\sigma(\nu-\opK)$ on $\DD(\nu)$ for $\sigma \in (0, \infty)$.
There is $K>0$, depending only on $\sigma,d$ and $\nu$, such that the
semigroup $(\opT(t))_{t\ge0}$ generated by $\opJ-\opR$ satisfies
\begin{equation}\label{eq:lorentzsharp}
 \left|\norm{\opT(t)-\PiInf}^2-1
  +\sigma c_\nu t^3\right|
 \le Kt^4
\end{equation}
for $t\ge0$ where $c_\nu$ is defined as in \eqref{eq:c_nu}. In particular, it holds that
\[
 \norm{\opT(t)-\PiInf}^2
 =1-\sigma c_\nu t^3
     +\bigO(t^4),\qquad t\to0_+.
\]
\end{proposition}
\begin{proof}
By \eqref{eq:comparison-energy} and \cref{lem:lorentzgramian},
\[
 \norm{\opT_{e_1}(t)}^2
 =1-\sigma c_\nu t^3
     +\bigO(t^4),\qquad t\to0_+.
\]
Apply \cref{thm:modal} with $I=\mathbb Z^d\setminus\{0\}$ and
$\omega_k=|k|$. Using the modal decomposition \eqref{eq:modal bgk},
\begin{align*}
     \norm{\opT(t) - \PiInf}^2
    &= \max\bigl\{ \mathrm{e}^{-2\sigma t}, \sup\limits_{k \in I} \norm{\opT_k(t)}^2  \bigr\} \\
    &= \max\bigl\{ \mathrm{e}^{-2\sigma t}, \norm{(\opT_{e_1})_I(t)}^2  \bigr\} \\
    &= \max\bigl\{ \mathrm{e}^{-2\sigma t}, 1- \sigma c_\nu t^3
     +\bigO(t^4)  \bigr\}, \ t \to 0_+.
\end{align*}
It follows that \eqref{eq:lorentzsharp} holds which completes the proof.
\end{proof}

Now suppose $\sigma\in L^\infty(\TT^d)$ and
\begin{equation}\label{eq:ratebounds}
 0<\sigma_-\le\sigma(\zeta)\le\sigma_+<\infty
 \quad\text{almost everywhere}.
\end{equation}
In general, it is not possible to decompose $\opJ - \opR$ using a modal decomposition. However, $\opR = \sigma (\nu -\opK)$ satisfies
\begin{equation}\label{eq:rateordering}
 \forall x \in \DD(\opR):\, \sigma_-\langle x, (\nu-\opK)x\rangle\le\langle x, \opR x\rangle\le\sigma_+\langle x, (\nu-\opK)x\rangle,
\end{equation}
which will allow us to apply the comparison principle. We refer to \cite{dietert2022quantitative} for the case where $\sigma$ can vanish on a subset of the domain.

\begin{proposition}\label{thm:lorentzvariable}
Suppose that $\HH$ is defined as in \eqref{eq:hilbert bgk},
$\mathsf\Pi$ and $\PiInf$ are as in \eqref{eq:def projections},
$\opJ$ is defined in \eqref{eq:free transport} and
$\opR=\sigma(\nu-\opK)$ on $\DD(\nu)$ where $\sigma$
satisfies \eqref{eq:ratebounds} and let $(\opT(t))_{t\ge 0}$ denote the contraction semigroup generated by $\opJ - \opR$.
There is $K>0$, depending only on $\sigma_-,\sigma_+,d$ and $\nu$, such that
\begin{equation}\label{eq:lorentzvariablebounds}
\begin{gathered}
 1-\sigma_+ c_\nu t^3-Kt^4 \le \norm{\opT(t)-\PiInf}^2
 \le1- \sigma_- c_\nu t^3+Kt^4
 \end{gathered}
\end{equation}
with the $c_\nu$ in \eqref{eq:c_nu}.
In particular, $\norm{\opT(t)-\PiInf}=1-\Theta(t^3)$ as $t\to0_+$.
\end{proposition}
\begin{proof}
Let $(\opT_{2}(t))_{t \ge 0}$ be the semigroup generated by $\opJ - \sqrt{\sigma_-\sigma_+}(\nu - \opK)$ and $(\opT_1(t))_{t \ge 0}$ the one generated by $\opJ - \sigma (\nu - \opK)$. We can apply item \textup{(c)} in \cref{cor: decay comparison} with $\opR_1 = \sigma(\nu - \opK)$ and $\opR_2 = \sqrt{\sigma_-\sigma_+}(\nu - \opK)$ with $ A = \sqrt{\frac{\sigma_+}{\sigma_-}}$ on the Hilbert space $\ker\PiInf$ to obtain the claim.
\end{proof}

\begin{remark}\label{rem:lorentz}
Similar arguments apply to the Lorentz kinetic equation considered
in \cite{achleitner2025hypocoercivity},
\begin{equation*}
 \partial_t f+n\cdot\nabla_\zeta f
 =\sigma(\zeta)\left(\int_{\mathbb S^{d-1}}
f(t,\zeta,m)\dd m-f(t,\zeta,n)\right)
\end{equation*}
on $\TT^d\times\mathbb S^{d-1}$, with $d\ge2$ and normalized
surface measure $\dd m$. Here the relevant constant originates from
$\int m_1^2\dd m=\frac{1}{d}$. In $L^2(\dd\zeta\dd m)$, with $\PiInf$
the projection onto the global equilibria, for constant $\sigma>0$,
\begin{equation}\label{eq:lorentz short}
 \norm{\opT(t)-\PiInf}^2
 =1-\frac{\sigma}{6d}t^3+\bigO(t^4),\qquad t\to0_+.
\end{equation}
For $\nu = 1$ in \cref{thm:lorentzconstant}, the coefficient $\frac \sigma 6$
is independent of $d$ whereas the coefficient $\frac\sigma {6d} $ in
\eqref{eq:lorentz short} tends to zero as $d\to\infty$.
\end{remark}

\subsection{A nonlinear BGK-type model}\label{sec:nonlinearproof}
We will now consider a class of nonlinear BGK-type models. 
Uniform long-time decay rates of similar nonlinear models were, for example, studied in \cite{achleitner2018bgk, favre2023hypocoercivity, arnold2026long, pirner2026hypocoercivity}.
The idea is to use \cref{prop:damping-comparison} to reduce the discussion to that of linear BGK-type models discussed in Section~\ref{sec:lorentz}. This is possible since we formulated our comparison principle with time-varying dissipative part.
The models considered here are of the form
\begin{equation}\label{eq:bgk nonlinear}
    \partial_t f+v\cdot\nabla_\zeta f
    =\rho_f^\alpha\bigl(\opK f-\nu f\bigr),
    \qquad f(t=0)=f_0,
\end{equation}
with $f = f(t, \zeta, v)$ and $(\zeta,v)\in\TT^d\times\RR^d$ where $d\in\NN$, $\alpha\in\RR$,
$\rho_f(t,\zeta)=\int_{\RR^d}f(t,\zeta,v)\,\mathrm{d}v$.
We again assume that $\nu:\RR^d\to[1,\infty)$ satisfies \eqref{eq:ass nu}
and that
$\opK$ is defined as in \eqref{eq:scattering intro}.
Throughout this subsection, all norms and inner products are in the space
$\HH$ defined in \eqref{eq:hilbert bgk}.
For $A>1$ and $r>0$, set
\begin{equation}\label{eq:admissible-class}
\begin{split}
     \mathcal A&:=\left\{f_0\in\HH:\
 A^{-1}\MM\le f_0\le A\MM\right\} \\
\mathcal{A}_r &:= \{f_0 \in \mathcal{A}\, |\, \|f_0-\PiInf f_0\|_{L^2(\mathrm d\mu)}=r\}
\end{split}
\end{equation}
and define
\begin{equation}
    (\PiInf f_0)(\zeta,v)
 :=\MM(v)\iint_{\TT^d\times\RR^d}
              f_0(\xi,w)\,\mathrm d\xi\,\mathrm dw. \label{eq:piinf}
\end{equation}
Then $\|f_0-\PiInf f_0\|_{L^2(\mathrm d\mu)}
\le (A-A^{-1})/2$ for all $f_0\in\mathcal A$.
We write $\opS(t)f_0$ for the unique mild solution to \eqref{eq:bgk nonlinear} with initial condition $f_0$ which satisfies
$\opS(t)f_0\in\mathcal A$ and mass conservation $\PiInf \opS(t) f_0 = \PiInf f_0$ for $t \ge 0$, see \cref{prop:nonlinear-wellposedness} in the appendix.

\begin{theorem}\label{thm:bgknonlinear}
Let $\alpha\in\RR$, $A>1$ and $d \in \mathbb{N}$, let $\nu:\mathbb{R}^d\rightarrow[1,\infty)$ be measurable and satisfy \eqref{eq:ass nu}, $\HH$ be defined as in \eqref{eq:hilbert bgk}, $\opK$ as in
\eqref{eq:scattering intro} and $\PiInf$ as in \eqref{eq:piinf}.
There are $K > 0$, $K_1, c_1: (0, \frac{A-A^{-1}}2) \to (0, \infty)$,
such that, for every
$0<r<\frac{A-A^{-1}}2$, the mild solutions $\opS(t) f_0$ for $f_0 \in \mathcal A$ of \eqref{eq:bgk nonlinear} satisfy
\begin{equation}\label{eq:bgk nonlinear asser 1}
\begin{split}
 1-c_1(r)t^3-K_1(r) t^4
 &\le
 \frac{1}{r^2}\sup_{f_0\in\mathcal A_r}
       \|\opS(t)f_0-\PiInf f_0\|^2\le 1-ct^3+Kt^4,
\end{split}
\end{equation}
for $t\ge0$ where $
 c={A^{-\lvert\alpha\rvert}} c_\nu$, with $c_\nu = \frac{1}{6}\int_{\RR^d}v_1^2\nu(v)\MM(v)\dd v$ and $\mathcal A, \mathcal{A}_r$ as in
\eqref{eq:admissible-class}.
Moreover, $c_1(r) = c + \bigO(r)$ and $K_1(r) \to K$, $r \to 0_+$.
Thus, for every $0<r<\frac{A-A^{-1}}2$,
\begin{equation}\label{eq:bgk nonlinear asser 2}
 \sup_{f_0\in \bigcup\limits_{0 < s \le r} \mathcal A_s}
 \frac{\|\opS(t)f_0-\PiInf f_0\|^2}
      {\|f_0-\PiInf f_0\|^2}
 =1-ct^3+\bigO(t^4),\quad t\to0_+.
\end{equation}
\end{theorem}

\begin{proof}
\emph{Step 1 (upper bound):} Let $f(t)=\opS(t)f_0$.
By \Cref{prop:nonlinear-wellposedness}, it holds that
\begin{equation}\label{eq:bounds}
 A^{-1}\MM(v)\le f(t,\zeta,v)\le A\MM(v)
\end{equation}
for every $t\ge0$ and almost all $(\zeta,v)\in\TT^d\times\RR^d$.
Integrating \eqref{eq:bounds} with respect to the  velocity yields
\begin{equation}\label{eq:nonlinear-rate-bounds}
 A^{-\lvert\alpha\rvert}\le\rho_f(t,\zeta)^\alpha
                           \le A^{\lvert\alpha\rvert}.
\end{equation}
For this fixed trajectory, let $\sigma_{f,\alpha}(t,\zeta):=\rho_f(t,\zeta)^\alpha$ and
$\opR_f(t):=\sigma_{f,\alpha}(t)(\nu-\opK)$ on $\DD(\nu)$,
where $\sigma_{f,\alpha}(t)$ denotes multiplication by
$\sigma_{f,\alpha}(t,\zeta)$.
This multiplication operator commutes with $\nu$ and $\opK$.
Hence $\opR_f(t)$ is self-adjoint and accretive on $\DD(\nu)$ and
\begin{equation}\label{eq:nonlinear-operator-order}
 A^{-\lvert\alpha\rvert}(\nu-\opK)
 \le\opR_f(t)\le
 A^{\lvert\alpha\rvert}(\nu-\opK).
\end{equation}
With $\opJ = - v \cdot \nabla_\zeta$ as in \eqref{eq:free transport}, the function $h(t):=f(t)-\PiInf f_0$ solves the linear equation with this
prescribed time-dependent coefficient,
\begin{equation}\label{eq:trajectory-linear-equation}
 \partial_t h=(\opJ-\opR_f(t))h,
 \qquad h(0)=f_0-\PiInf f_0.
\end{equation}
By \cref{prop:nonlinear-wellposedness}, the assumptions of \Cref{rem:comparison-solutions} and hence the ones of \Cref{prop:damping-comparison} are satisfied.
Hence \cref{prop:damping-comparison}, applied with $\opR_2(t) = \opR_f(t)$ and $\opR_1(t) = (\nu - \opK)$ with $A^{|\alpha|}$ plugged in for $A$, yields $K = K_{A,\alpha,d,\nu}>0$,
independent of $f_0$, such that
\begin{equation}
    \norm{f(t)-\PiInf f_0}^2
 \le\bigl(1-A^{-|\alpha|} c_\nu t^3+Kt^4\bigr)\norm{f_0 -  \PiInf f_0}^2, \label{eq:upper bound nonlinear}
\end{equation}
for $t\ge 0$,
where $c_\nu$ defined as in \eqref{eq:c_nu}.

\emph{Step 2 (lower bound):} Let
$0<r<\frac{A-A^{-1}}2$ and set $m=(A+A^{-1})/2$. Choose $\rho_{0, r} \in C^\infty(\TT^d; \RR)$ such that
\begin{equation}
    \int_{\TT^d}\rho_{0, r}\dd\zeta=0,\qquad
 \norm{\rho_{0, r}}_{L^2(\TT^d)}=1,\qquad
 A^{-1}\le m+r\rho_{0, r}\le A.\label{eq:ax rho}
\end{equation}
Such a choice is possible and implies $\lim\limits_{r \to \frac{A-A^{-1}}{2}}\|\nabla \rho_{0, r}\|^2_{L^2(\TT^d)} = \infty$.
For each $t\ge0$, take
\[
 f_{0,r,t}:=m\MM+r\opU(-t/2)(\MM\rho_{0, r}),
 \qquad h_{0,r,t}:=f_{0,r,t}-\PiInf f_{0,r,t},
\]
where $(\opU(t))_{t \in \RR}$ is the unitary group generated by $\opJ$,
so that $f_{0,r,t}\in\mathcal A$.
It holds that
\begin{equation}\label{eq:bounds transport}
 A^{-1}\MM\le\opU(s)f_{0,r,t}\le A\MM,
 \qquad s\in\RR,
\end{equation}
$\PiInf f_{0,r,t}=m\MM$ and $\norm{h_{0,r,t}}=r$.
Define \[\opG_{A^{-|\alpha|},t}f_0 = A^{-|\alpha|}\int_0^t \opT(s)^* (\nu -\opK) \opT(s) f_0\dd s\] for $f_0 \in \DD(\opJ) \cap \DD(\nu)$ where $(\opT(t))_{t \ge 0}$ is the semigroup with generator
$\opJ-A^{-|\alpha|}(\nu-\opK)$.
By \eqref{eq:plug in M} in \cref{lem:lorentzgramian} and \eqref{eq:ass nu}, we get
\begin{align}
 \ip{h_{0,r,t}}{\opG_{A^{-|\alpha|},t}h_{0,r,t}} \nonumber 
 &= r^2A^{-|\alpha|}\int_{0}^{t}
        \norm{\sqrt{\nu-\opK}\opT(s) \opU(-t/2) (\MM \rho_{0, r})}^2\dd s   \nonumber \\
 & = r^2A^{-|\alpha|} \sum_{k\in\mathbb Z^d}|\rho_{0, r}^{(k)}|^2
   \int_{0}^{t}
       \norm{\sqrt{\nu-\opK}\opT_k(s) \opU_k(-t/2) \MM}^2\dd s  \label{eq:gramianconsrho} \\
& = r^2A^{-|\alpha|}\sum_{k\in\mathbb Z^d}  \bigl(  |\rho_{0, r}^{(k)}|^2 
   \int_{0}^{t}
       \norm{\sqrt{\nu-\opK}\opT_{|k|e_1}(s) \opU_{|k|e_1}(-t/2) \MM}^2\dd s \bigr) \nonumber \\
 & \le r^2 \sum_{k\in\mathbb Z^d}|\rho_{0, r}^{(k)}|^2 \bigl( A^{-|\alpha|}
       \frac{c_\nu}{2} 
       |k|^2t^3 + \bigO(|k|^3t^4) \bigr), \nonumber \\
& \le r^2 \bigl( \norm{\nabla\rho_{0, r}}_{L^2(\TT^d)}^2 A^{-|\alpha|}
       \frac{c_\nu}{2} 
       t^3 + \bigO(\norm{\rho_{0, r}}_{H^{3/2}(\TT^d)}^2 t^4) \bigr), \nonumber
\end{align}
with the Fourier series $\rho_{0, r}(\zeta)=\sum_{k\in\mathbb Z^d}
 e^{\ii k\cdot\zeta}\rho_{0, r}^{(k)}$.
Letting $h$ denote the solution of \eqref{eq:trajectory-linear-equation} with initial condition $h(0) = h_{0, r, t}$ and combining \Cref{prop:damping-comparison}, \eqref{eq:nonlinear-operator-order} and \eqref{eq:gramianconsrho},  
\begin{equation}\label{eq:estgramiantrac}
\begin{aligned}
 &\int_0^t \norm{\sqrt{\opR_f(s)} h(s)}^2\dd s
 \le A^{2|\alpha|}
       \ip{h_{0,r,t}}{\opG_{A^{-|\alpha|},t}h_{0,r,t}}\\
 &\quad \le r^2 \bigl( \norm{\nabla\rho_{0, r}}_{L^2(\TT^d)}^2 A^{|\alpha|}
       \frac{c_\nu}{2} 
       t^3 + \bigO(\norm{\rho_{0, r}}_{H^{3/2}(\TT^d)}^2t^4) \bigr)
\end{aligned}
\end{equation}
where $\opR_f(s) = \sigma_{\opS(s) f_{0, r, t}, \alpha} (\nu - \opK)$.
Combining \eqref{eq:comparison-energy} and \eqref{eq:estgramiantrac} implies
\begin{equation}
    \begin{split}
        &\norm{\opS(t)f_{0,r,t}-\PiInf f_{0,r,t}}^2 \ge r^2\bigl(1 -{\norm{\nabla\rho_{0, r}}_{L^2(\TT^d)}^2A^{|\alpha|}}
       c_\nu  t^3
        - \bigO(\norm{\rho_{0, r}}_{H^{3/2}(\TT^d)}^2 t^4)\bigr).
    \end{split}
        \label{eq:lower bound nonlinear}
\end{equation}
Taking the supremum proves the lower bound in
\eqref{eq:bgk nonlinear asser 1}, with $c_1(r) = \norm{\nabla\rho_{0, r}}_{L^2(\TT^d)}^2 A^{|\alpha|}c_\nu$.

\emph{Step 3 (refine the lower bound):} We now prove $c_1(r) = c + \bigO(r)$, $r\to 0_+$ for a suitable choice of $\rho_{0, r}$. Indeed, suppose
$2\sqrt2r\le A-A^{-1}$ and choose
\begin{equation}
     \rho_{0, r}(\zeta):=\sqrt2\cos\zeta_1,
 \qquad
 m:=\begin{cases}
       A^{-1}+\sqrt2 r,&\alpha\ge0,\\
       A-\sqrt2r,&\alpha<0.
     \end{cases}\label{eq:choice rho}
\end{equation}
Then
\[
 \norm{\rho_{0, r}}_{L^2(\TT^d)}
 =\norm{\nabla\rho_{0, r}}_{L^2(\TT^d)}=1,
 \qquad
 \norm{\rho_{0, r}}_{L^\infty(\TT^d)}=\sqrt2.
\]
With $f_{0,r,t}$ and $h_{0,r,t}$ defined as above, we again have
$f_{0,r,t}\in\mathcal A$, $\PiInf f_{0,r,t}=m\MM$ and
$\norm{h_{0,r,t}}=r$.
Then
\begin{equation}\label{eq:sharper bounds}
 (m-\sqrt2r)\MM\le f_{0,r,t}\le(m+\sqrt2r)\MM.
\end{equation}
\Cref{prop:nonlinear-wellposedness} yields
\[
 (m-\sqrt2r)\MM(v)\le f(s,\zeta,v)\le(m+\sqrt2r)\MM(v)
\]
for $f(s)=\opS(s)f_{0,r,t}$ and $s\ge0$.
The mean value theorem on $[A^{-1},A]$
and \eqref{eq:nonlinear-rate-bounds} imply
\[
\begin{aligned}
 A^{-|\alpha|}
 \le\sigma_{f,\alpha}(s,\zeta)
 &\le\min\left\{
     A^{|\alpha|},\,
     A^{-|\alpha|}
       +2\sqrt2|\alpha|A^{|\alpha-1|}r
     \right\}
\end{aligned}
\]
and hence, for $t \ge 0$,
\begin{equation}\label{eq:nonlinear-operator-order-sharper}
 A^{-\lvert\alpha\rvert}(\nu-\opK)
 \le\opR_f(t)\le
 \min\left\{
     A^{|\alpha|},\,
     A^{-|\alpha|}
       +2\sqrt2|\alpha|A^{|\alpha-1|}r
     \right\}(\nu-\opK).
\end{equation}
We set $\tilde c_1(r) := c_\nu \min\left\{
     A^{|\alpha|},\,
     A^{-|\alpha|}
       +2\sqrt2|\alpha|A^{|\alpha-1|}r
     \right\} = c + \bigO(r), \ r\to 0_+$.
Using the sharper bound \eqref{eq:nonlinear-operator-order-sharper} instead of
\eqref{eq:nonlinear-operator-order} and
$\norm{\nabla\rho_{0, r}}_{L^2(\TT^d)}^2=1$,
\eqref{eq:estgramiantrac} refines to
\[
\begin{aligned}
 \int_0^t \norm{\sqrt{\opR_f(s)} h(s)}^2\dd s
 &\le A^{|\alpha|}\min\left\{
     A^{|\alpha|},\,
     A^{-|\alpha|}
       +2\sqrt2|\alpha|A^{|\alpha-1|}r
     \right\}
       \ip{h_{0,r,t}}{\opG_{A^{-|\alpha|},t}h_{0,r,t}}\\
 &\le \frac12 r^2 \bigl( \tilde c_1(r)t^3 + Kt^4\big)
\end{aligned}
\]
by possibly enlarging $K$ if necessary.
Consequently, \eqref{eq:comparison-energy} implies, given $t\ge 0$, that
\begin{equation}
    \norm{\opS(t)f_{0,r,t}-\PiInf f_{0,r,t}}^2
 \ge r^2\bigl(1- \tilde c_1(r)t^3 - K t^4\bigr), \qquad 0 < r \le \frac{A - A^{-1}}{2 \sqrt{2}}.\label{eq:lower bound nonlinear small r}
\end{equation}
The claims follow from combining \eqref{eq:upper bound nonlinear}, \eqref{eq:lower bound nonlinear} and \eqref{eq:lower bound nonlinear small r}. Indeed, choose
\[
\begin{gathered}
c_1(r) = \begin{cases}
    \tilde c_1(r) &\text{ if $r \le \frac{A-A^{-1}}{2\sqrt{2}}$}\\
    \norm{\nabla\rho_{0, r}}_{L^2(\TT^d)}^2A^{|\alpha|} c_\nu &\text{ otherwise}
\end{cases},\\
K_1(r) = \begin{cases}
    K &\text{ if $r \le \frac{A - A^{-1}}{2\sqrt 2}$} \\
    \tilde K\|\rho_{0, r}\|^2_{H^{3/2}(\TT^d)}&\text{ otherwise}
\end{cases}
\end{gathered}
\]
for a suitable $\tilde K > 0$
with $\rho_{0,r}$ chosen as in \eqref{eq:choice rho} for $r\le \frac{A-A^{-1}}{2\sqrt 2 }$ and an arbitrary choice of $\rho_{0, r}$ satisfying \eqref{eq:ax rho} otherwise.
Finally, \eqref{eq:bgk nonlinear asser 2} follows directly from \eqref{eq:bgk nonlinear asser 1}.
\end{proof}

We record the following corollary of \cref{thm:bgknonlinear} which relates our short-time estimates to the long-time estimates produced in \cite{evans2026class}.
We state this result for an equation arising from rescaling \eqref{eq:bgk nonlinear},
\begin{equation}\label{eq:bgk nonlinear delta}
    \partial_t f+\frac{1}{\delta}v\cdot\nabla_\zeta f
    =\frac{1}{\delta^2}\rho_f^\alpha\bigl(\opK f-\nu f\bigr),
    \qquad f(t=0)=f_0.
\end{equation}

\begin{corollary}\label{cor:long-time}
    Let $\alpha\in\RR$, $A>1$ and $d \in \mathbb{N}$, let $\nu$ be measurable and satisfy \eqref{eq:ass nu}, $\opK$ be defined as in
\eqref{eq:scattering intro} and $\PiInf$ as in \eqref{eq:piinf}.
Given $\delta > 0$ there are $C, \kappa_\delta > 0$ such that
\[
\|\opS_\delta(t) f_0 - \PiInf f_0\|_{L^2(\dd\mu)} \le C \mathrm{e}^{-\kappa_\delta t}\, \| f_0 - \PiInf f_0\|_{L^2(\dd\mu)}
\]
for all $t \ge 0$, $f_0 \in \mathcal{A}$ where $\mathcal{A}$ is defined as in \eqref{eq:admissible-class} and $\opS_\delta(t)f_0$ is the mild solution of \eqref{eq:bgk nonlinear delta} with initial condition $f_0$, see \cref{app:wellposedness}. Moreover, one can choose $\kappa_\delta = \kappa$ independently of $\delta$ if $\delta \le 1$ and $\kappa_\delta = \Theta(\delta^{-2})$ as $\delta \to \infty$.
\end{corollary}

\begin{proof}
    The proof uses standard arguments about the stability of semigroups \cite{engel2000one}. We include the adaptation to our situation for completeness.
    In the proof of the upper bound in \cref{thm:bgknonlinear}, it was shown that the upper bound of \eqref{eq:bgk nonlinear asser 1} also holds for $r = (A - A^{-1})/{2}$ and hence, given $f_0 \in \mathcal{A}$,
    \[
    {\norm{\opS(t) f_0 - \PiInf f_0}^2} \le \bigl(1 - c t^3 + K t^4\bigr) {\norm{f_0 - \PiInf f_0}^2}
    \]
    for $t \ge 0$. Set $f_1(t) = \opS_1(t) f_0$, $f_2(t) = \opS_\delta(\delta t)f_0$, $\opR_1(t) = \rho_{f_1(t)}^\alpha (\nu - \opK)$ and $\opR_2(t) = \frac{1}{\delta} \rho_{f_2(t)}^\alpha (\nu - \opK)$. Hence for $h_j(t) = f_j(t) - \PiInf f_0$, it holds that
    \begin{align*}
        \partial_t h_j(t) &= \opJ h_j(t) -\opR_j(t) h_j(t), \quad h_j(0) = f_0 - \PiInf f_0,\quad j = 1,2.
    \end{align*}
    Moreover, \eqref{eq:strongly measurable}--\eqref{eq:comparison-mixed-energy} hold with $h_j(t)$ and $f_0 - \PiInf f_0$ in place for $x_j(t)$ and $x_0$, respectively.
    Consequently, the comparison principle, \cref{prop:damping-comparison} applies and we obtain
    \begin{equation}\label{eq:pre iterate}
        \norm{\opS_\delta(\delta t) f_0 - \PiInf f_0}^2 \le \bigl(1 - \beta (ct^3 - K t^4)\bigr) \norm{f_0 - \PiInf f_0}^2
    \end{equation}
    for $\beta = A^{-2|\alpha|}\begin{cases}
        \delta &\text{ if $\delta \le 1$}\\
        \delta^{-1} &\text{ if $\delta \ge 1$}
    \end{cases}$. 
    Suppose that $\delta \le 1$, hence $\beta = A^{-2|\alpha|}\delta$. Then iterating \eqref{eq:pre iterate} $\lceil \delta^{-1}\rceil$ times and using $\lceil a \rceil \le 2 a$ for $a \ge 1$ yields 
    \begin{align*}
        \norm{\opS_\delta(2t_0)f_0 - \PiInf f_0}^2 &\le  \norm{\opS_\delta(\lceil \delta^{-1} \rceil \delta t_0)f_0 - \PiInf f_0}^2 \\
        &\le (1 - \delta q )^{\lceil \delta^{-1}\rceil} \norm{f_0 - \PiInf f_0}^2 \\
        &\le \bigl(1 - \lceil \delta^{-1} \rceil^{-1} q / 2 \bigr)^{\lceil \delta^{-1}\rceil} \norm{f_0 - \PiInf f_0}^2 \\
        &\le \mathrm{e}^{- q / 2} \norm{f_0 - \PiInf f_0}^2
    \end{align*}
    for some $t_0 > 0$ such that $q := A^{-2|\alpha|} (c t^3_0 - K t_0^4) > 0$.
    With $p = \mathrm{e}^{-q/4}$, it follows that
    \[
    \|\opS_\delta(t) f_0 - \PiInf f_0\| \le p^{\lfloor\frac{t}{2t_0} \rfloor} \| f_0 - \PiInf f_0\|
    \]
    which yields the claim for $\delta \le 1$ with $C = p^{-2}$ and $\kappa = -\frac{\log p}{2 t_0}$.

    Now suppose $\delta > 1$, hence $\beta = A^{-2|\alpha|} \delta^{-1}$. Iterating \eqref{eq:pre iterate}, we get
    \begin{align*}
        \norm{\opS_\delta(2\delta^2 t_0) f_0 - \PiInf f_0}^2 &\le \norm{\opS_\delta(\lceil \delta \rceil \delta t_0) f_0 - \PiInf f_0}^2
        \\ &\le \bigl(1 - \delta^{-1} q \bigr)^{\lceil \delta \rceil} \norm{f_0 - \PiInf f_0}^2\\
        &\le \bigl(1 - \lceil\delta\rceil^{-1} q / 2 \bigr)^{\lceil \delta \rceil} \norm{f_0 - \PiInf f_0}^2\\
        &\le \mathrm{e}^{-q/2} \norm{f_0 - \PiInf f_0}^2.
    \end{align*}
    Hence 
    \[
    \|\opS_\delta(t) f_0 - \PiInf f_0\| \le p^{\lfloor\frac{t}{2\delta^2 t_0} \rfloor} \| f_0 - \PiInf f_0\|
    \]
    yielding the claim for $\delta \ge 1$ with $C = p^{-2}$ and $\kappa_\delta = -\frac{\log p}{2\delta^2 t_0}$.
\end{proof}
\section{Conclusion}\label{sec:conclusion}
In this paper, we presented a modular toolbox to quantitatively compare the long- and short-time decay of degenerately dissipative systems. This is based on the comparison principle \cref{prop:damping-comparison}. We generalize the transfer of short-time norm estimates to modal decompositions in \cite{achleitner2025hypocoercivity, achleitner2025modal, roschkowski2025long} and obtain new long-time transfer estimates. Moreover, we obtain new results on hypocoercivity without confinement without assuming $\Pi \opJ \Pi = 0$ with $\Pi$ being the projection onto the kernel of $\opR$.
The framework was applied to a nonlinear BGK-type equation to demonstrate its usefulness beyond linear equations and illustrate the application of it.

\section*{Acknowledgements}

The authors would like to thank Volker Mehrmann for his
valuable feedback on the manuscript.

\section*{Funding}

This work was funded by the Deutsche Forschungsgemeinschaft
(DFG, German Research Foundation) -- Project-ID 531152215
-- CRC 1701.

\section*{Declaration of competing interests}

The authors declare that they have no competing interests.

\section*{Data availability}

No data were used for the research described in this article.

\section*{Declaration of generative AI and AI-assisted
technologies in the manuscript preparation process}

During the preparation of this work, the authors used
ChatGPT-6.2 Astra with Ultra effort (OpenAI) and Claude Opus 5.5 with Max effort
(Anthropic) to identify relevant literature and to proofread
the manuscript.

The only substantial mathematical contribution of generative
AI to this work was to supply a proof of
\cref{prop:damping-comparison} under the additional assumption that $\opR_1$ and $\opR_2$ are time-independent, the statement of which was
formulated by the authors. Prior to using generative AI,
the authors had independently established the result under
the additional assumption that $\opR_1(t)$ and $\opR_2(t)$
are bounded. 
The authors subsequently verified the
mathematical correctness of the AI-generated proof, generalized the result to the time-dependent setting present in this manuscript and
modified the presentation.

After using these tools, the authors reviewed and edited
the content as needed and take full responsibility for
the content of the published article.

\bibliographystyle{plainnat-eprint}
\bibliography{references}

\appendix
\renewcommand{\thetheorem}{\Alph{section}.\arabic{theorem}}
\aliascntresetthe{lemma}
\aliascntresetthe{proposition}
\section{Well-posedness of the nonlinear BGK-type model}
\label{sec:wellposedness}
\label{app:wellposedness}

We follow \cite[Proposition~3.1]{evans2026class} to prove the well-posedness of \eqref{eq:bgk nonlinear delta}. In the proof of Theorem~\ref{thm:bgknonlinear}, we need that, given $0 < B < A$, initial conditions
\begin{equation}\label{eq:ass f0}
    f_0 \in L^1(\TT^d \times \RR^d), \quad B \MM \le f_0 \le A\MM 
\end{equation}
yield solutions $f$ of \eqref{eq:bgk nonlinear} with
\begin{equation}\label{eq:conc f}
    f \in C([0, \infty); L^1(\TT^d \times \RR^d)), \quad \forall t\ge 0:\, B \MM \le f(t) \le A\MM,
\end{equation}
which is slightly stronger than the case $B= A^{-1}$ considered in \cite{evans2026class}. Moreover, \cite{evans2026class} considers the case $\nu = 1$, here we consider the more general case that $\nu$ satisfies~\eqref{eq:ass nu}. However, only minor modifications of the arguments in \cite{evans2026class} are necessary to obtain \eqref{eq:conc f} in our setting, which is shown in the next proposition.

\begin{proposition}\label{prop:nonlinear-wellposedness}
Let $0<B < A$, $\alpha \in \RR$ and $\delta > 0$, suppose that $\nu: \RR^d \to [1, \infty)$ is measurable and satisfies \eqref{eq:ass nu} and let $\opK$
be given by \eqref{eq:scattering intro}. If
$f_0$ satisfies \eqref{eq:ass f0}, then \eqref{eq:bgk nonlinear delta} has a unique mild solution $f$ satisfying
\eqref{eq:conc f} which means that
\begin{equation}\label{eq:mild bgk}
    f(t) = \opU_\delta(t) f_0 + \delta^{-2}\int_0^t \opU_\delta(t-s) \rho_{f(s)}^\alpha (\opK f(s) - \nu f(s)) \dd s
\end{equation}
for all $t \ge 0$ understood as a Bochner integral in $\HH = L^2(\MM^{-1}\dd \zeta \dd v)$, with $(\opU_\delta(t))_{t \ge0}$ being defined by $(\opU_\delta(t) g)(\zeta, v) = g(\zeta - \delta^{-1} vt, v)$ for $g\in \HH$. Moreover, for $\tau>0$,
\begin{equation}\label{eq:strongly measurable bgk}
    \begin{split}
        &\text{$\rho_{f(t)}^\alpha (\opK f(t) - \nu f(t))$ strongly measurable}\text{,}\\
        &\text{$\int_0^\tau \norm{\rho_{f(t)}^\alpha (\opK f(t) - \nu f(t))}_{\HH}\dd t < \infty$}.
    \end{split}
\end{equation}
In particular, it holds that \begin{equation}\label{eq:mass cons bgk}
    \iint\limits_{\TT^d \times \RR^d} f(t, \zeta, v) \dd v\dd\zeta = \iint\limits_{\TT^d \times \RR^d} f_0(\zeta, v) \dd v\dd\zeta
\end{equation} for all $t \ge 0$.
\end{proposition}

\begin{proof}
    For $T > 0$, set \[\mathcal V =\{ f \in C([0, T]; L^1(\TT^d \times \RR^d))\,|\, B \MM \le f \le A\MM,\, f(t=0) = f_0\}\] which is a complete metric space equipped with the metric \[d(f, g) = \sup\limits_{0\le t\le T} \norm{ \nu(f(t) - g(t))}_{L^1(\TT^d\times \RR^d)}.\] Given $f \in \mathcal{V}$, let $\Gamma(f)$ denote the solution to the transport equation
    \[
    \partial_t g + \delta^{-1}v \cdot \nabla_\zeta g = \delta^{-2}\rho_f^\alpha (\opK f - \nu g), \quad g(t=0) = f(t=0).
    \]
    Then $\Gamma$ maps $\mathcal V$ into $\mathcal{V}$. Indeed, for $r = A \MM - g$, it holds that
    \[
    \partial_t r + \delta^{-1} v\cdot \nabla_\zeta r + \delta^{-2}\rho_f^\alpha \nu r = \delta^{-2}\rho_f^\alpha (A \nu \MM - \opK f).
    \]
    Using the method of characteristics and that $r(t=0)\ge 0$, $\rho_f \le A$ and the calculation \[
    \opK f \le A \opK \MM = A \nu \MM,
    \]
    it follows that $r \ge 0$ by standard considerations on the solvability of transport equations using characteristics and hence $g \le A \MM$ and similarly, $g\ge B \MM$.
    Given $f_1, f_2 \in \mathcal{V}$, $g_1 = \Gamma(f_1), g_2 = \Gamma(f_2)$ and $w = g_1 - g_2$, it follows that
    \begin{equation}\label{eq:w}
        \partial_t w + \delta^{-1} v\cdot \nabla_\zeta w + \delta^{-2}\rho_{f_1}^\alpha \nu w = \underbrace{\delta^{-2}\bigl((\rho_{f_1}^\alpha \opK f_1 - \rho_{f_2}^\alpha \opK f_2) - (\rho_{f_1}^\alpha - \rho_{f_2}^\alpha) \nu g_2\bigr)}_{=: S}.
    \end{equation}
    Multiplying by $\nu\, \mathrm{sgn}w$ and integrating in $\zeta, v$, we get 
    \begin{equation}
        \frac{\mathrm{d}}{\mathrm d
    t} \|\nu w\|_{L^1(\TT^d\times \RR^d)} + \lambda_0 \|\nu^2 w\|_{L^1(\TT^d\times \RR^d)} \le \|\nu S\|_{L^1(\TT^d\times \RR^d)}, \label{eq:pre gronwall}
    \end{equation}
    where $\lambda_0 = \delta^{-2}\min\bigl(A^\alpha, B^\alpha\bigr)$. Using that $f_1, f_2, g_2 \le A \MM$, it follows that
    \begin{align*}
        \|\nu S\|_{L^1(\TT^d\times \RR^d)} \le C \|\nu (f_1-f_2)\|_{L^1(\TT^d \times \RR^d)}
    \end{align*}
    with a constant $C>0$ that only depends on $\delta, \nu, A, B, \alpha$ and $d$. Since $\nu \ge 1$ and $w(t=0) = 0$, applying Gronwall's lemma to \eqref{eq:pre gronwall} implies
    \begin{align*}
        \|\nu w\|_{L^1(\TT^d \times \RR^d)}
    &\le C\int_0^t \mathrm{e}^{-\lambda_0 (t-s)} \|\nu(f_1(s) - f_2(s))\|_{L^1(\TT^d\times \RR^d)}\dd s\\
    &\le \frac{C}{\lambda_0}\bigl(1 - \mathrm{e}^{-\lambda_0 t}\bigr) \, d(f_1,f_2)
    \end{align*}
    and hence \[
    d(\Gamma(f_1), \Gamma(f_2)) \le \frac{C}{\lambda_0} \bigl(1 - \mathrm{e}^{-\lambda_0 T}\bigr) \, d(f_1, f_2).
    \]
    Here $\frac{C}{\lambda_0} \bigl(1 - \mathrm{e}^{-\lambda_0 T}\bigr) < 1$ provided that we choose $T > 0$ small enough. Using fixed point iteration and applying Banach's fixed point theorem in the metric space $\mathcal{V}$ and repeating this with initial conditions $f|_{t=T}, f|_{t=2T}, \dots$, there is $f$ with $f(t=0) = f_0$ satisfying \eqref{eq:conc f} that is an exponentially mild solution which means that
    \begin{align}\label{eq:exponentially mild}
            &f(t, \zeta, v) = \mathrm{e}^{-\delta^{-2}\int_0^t (\nu \rho_f^\alpha)(\tau, \zeta -\delta^{-1} v(t-\tau), v)\dd \tau} f_0(\zeta - \delta^{-1}vt, v) \\ &\quad + \delta^{-2}\int_0^t \mathrm{e}^{-\delta^{-2}\int_s^t (\nu \rho_f^\alpha)(\tau, \zeta - \delta^{-1}v(t-\tau), v)\dd \tau} \bigl(\rho_f^{\alpha} \opK f\bigr)(s, \zeta -\delta^{-1}v(t-s), v)\dd s.\nonumber
            \end{align}
    From \eqref{eq:exponentially mild}, we obtain \eqref{eq:mild bgk} by using that $0 \le \nu f \le A \nu\MM \in L^1([0, T] \times \TT^d \times \RR^d)$. Finally, \eqref{eq:strongly measurable bgk} follows since $f \le A\MM$ and hence
    \[|\rho^\alpha_{f(t)} (\opK f(t) - \nu f(t))| \le 2A\max(A^{\alpha}, B^{\alpha}) \nu \MM\] which yields
    \[
    \int_0^\tau \norm{\rho_{f(t)}^\alpha (\opK  - \nu )f(t)}_{\HH}\dd t \le 2\tau A\max(A^{\alpha}, B^{\alpha})\biggl(\int_{\RR^d} \nu(v)^2 \MM(v)\dd v\biggr)^{1/2} < \infty.
    \]
    The final assertion \eqref{eq:mass cons bgk} for all $t \ge 0$ follows from \eqref{eq:mild bgk} and \eqref{eq:strongly measurable bgk} combined
    which concludes the proof.
\end{proof}

\end{document}